\documentclass[11pt]{article}
\usepackage{amsmath,amssymb,amsthm,color}
\usepackage{graphicx}
\usepackage{enumitem}
\usepackage[margin=1.0in]{geometry}
\newtheorem{theorem}{Theorem}[section]
\newtheorem{remark}[theorem]{Remark}
\newtheorem{lemma}[theorem]{Lemma}
\newtheorem{proposition}[theorem]{Proposition}
\newtheorem{definition}[theorem]{Definition}
\newtheorem{corollary}[theorem]{Corollary}
\newtheorem{hypothesis}[theorem]{Hypothesis}
\date{}

\usepackage[utf8]{inputenc}\usepackage[T1]{fontenc}\usepackage{lmodern}
\usepackage{mathtools,booktabs,longtable,array,needspace}
\usepackage[hidelinks,hypertexnames=false]{hyperref}
\allowdisplaybreaks[2]
\newcommand{\A}{\mathcal A}
\newcommand{\B}{\mathcal B}
\newcommand{\LL}{\mathcal L}
\newcommand{\R}{\mathbb R}
\newcommand{\N}{\mathbb N}
\newcommand{\Z}{\mathbb Z}

\newcommand{\one}{\mathbf 1}

\newcommand{\dd}{\,d}
\newcommand{\norm}[1]{\left\lVert #1\right\rVert}

\newcommand{\osc}{\operatorname{osc}}
\newcommand{\Lip}{\operatorname{Lip}}
\newcommand{\diam}{\operatorname{diam}}
\newcommand{\supp}{\operatorname{supp}}
\newcommand{\dist}{\operatorname{dist}}

\newcommand{\gmet}{d_{\mathrm g}}
\newcommand{\dmet}{\mathfrak d_t}
\newcommand{\AP}{\textup{(AP)}}
\newcommand{\GNI}{\textup{(GNI)}}
\newcommand{\AW}{\textup{(AW)}}

\hypersetup{bookmarksnumbered=true,bookmarksopen=true,bookmarksopenlevel=1,%
 pdfauthor={Rasiel Chishti}}
\usepackage{microtype}
\title{Averaged windows and polynomial Fourier decay\\for Gibbs measures}
\author{Rasiel Chishti}
\begin{document}
\maketitle
\begin{abstract}
We study projections of invariant symbolic H\"older Gibbs measures under
finite contracting $C^{1+\varepsilon}$ interval systems, allowing arbitrary
overlaps. Let $Q_t$ denote the normalized transfer operator twisted by
the logarithmic derivative cocycle. An exponential saving over the length
of the window $[-e^{bn},e^{bn}]$ in the integral of
$\|Q_t^n1\|_{L^1}$ implies polynomial Fourier decay. We characterize this
saving by the probability that two independent histories with the same
future have nearly equal logarithmic scales. A stronger, dimension-dependent
bound gives an explicit decay exponent by an energy argument. We also
prove a high-frequency operator estimate under a geometric oscillation
condition on cylinders, without matching the regularity of the potential
to that of the maps. Examples include genuinely rough overlapping systems
with singular projections. An affine example shows why the window
condition cannot be necessary.

\end{abstract}
\section{Introduction}

The Fourier transform of a dynamically defined measure records cancellation
that is not visible from dimension or support alone. For a probability measure
$\mu$ on $\mathbb R$, we write
\[
  \widehat\mu(\xi)=\int e^{2\pi i\xi x}\,d\mu(x).
\]
The qualitative question is whether $\widehat\mu(\xi)\to0$ as
$|\xi|\to\infty$, that is, whether $\mu$ is a Rajchman measure.
The quantitative question asks for an estimate
$|\widehat\mu(\xi)|\leq C(1+|\xi|)^{-\beta}$ with $\beta>0$.
These questions require different amounts of information about the dynamics.
In particular, a qualitative non-lattice condition should be distinguished
from the estimates on growing frequency intervals needed for a power rate.

\subsection{Earlier work}

Fourier decay for Gibbs measures has a substantial history.
Jordan--Sahlsten \cite{fd-JS} proved polynomial decay for Gibbs measures
of dimension greater than $1/2$ for the Gauss map, subject to a tail
condition in the infinite-alphabet case.
Bourgain--Dyatlov \cite{fd-BD} established polynomial Fourier decay for
Patterson--Sullivan measures of convex co-compact hyperbolic surfaces,
using discretized sum-product estimates.
Sahlsten--Stevens \cite{fd-SS} obtained polynomial decay for non-atomic
equilibrium states of totally nonlinear full-branch expanding Markov
maps with bounded distortion and potentials with exponentially vanishing
variations: their
theorem treats the full-interval $C^2$ case and the strongly separated
analytic case. Thus Gibbs weights and transfer-operator methods were
already central to the subject.

A complementary line of work establishes qualitative decay under arithmetic
conditions. Li--Sahlsten \cite{fd-LS} proved the Rajchman property for
self-similar measures when two logarithmic contraction ratios have irrational
ratio, without separation. Algom--Rodriguez Hertz--Wang
\cite[Theorem 1.1]{ARHW} proved a derivative-cocycle aperiodicity
criterion for Bernoulli self-conformal measures of uniformly contracting
$C^{1+\epsilon}$ interval systems. In their Section 1.4 they explicitly
leave extension to a broader class of measures unproved.

Overlaps have also been incorporated into quantitative results.
Baker--Sahlsten \cite{fd-BS} proved spectral gaps and polynomial Fourier
decay for overlapping $C^2$ systems satisfying uniform non-integrability
(UNI), with Bernoulli weights. Independently, Algom--Rodriguez Hertz--Wang
\cite{fd-ARHWpoly} developed a cocycle version of Dolgopyat's method and
an effective renewal argument for self-conformal measures under smooth
nonlinearity hypotheses.
Baker--Khalil--Sahlsten \cite{fd-BKS} developed an $L^2$-flattening approach;
their Gibbs theorem for a pressure-zero $C^1$ potential combines a
twisted spectral gap, strong separation,
and uniform affine non-concentration in a smooth conformal setting.

Most closely, Leclerc--Paukkonen--Sahlsten
\cite[Theorems 1.1--1.2, \S\S1.2, 2.1]{fd-LPS} prove oscillatory
integral estimates, in particular power decay, for non-atomic Gibbs
projections in overlapping $C^{1+\alpha}$ systems under quantitative
nonlinearity (QNL). They use normalized potentials with summable
variations and a light-tail hypothesis; UNI and, for finitely many
branches, measure nonlinearity are verification criteria. Their
Section 2.1 describes lifting a potential on the attractor by the
coding map. Here the potential is given on the shift, and conditional
word probabilities are kept distinct from the masses of overlapping
geometric images. We focus on the operator estimates and on precisely
how much information about logarithmic scales is needed.

\subsection{Setting and contributions}

Let $\{f_i\}_{i\in\mathcal A}$ be a finite family of $C^{1+\epsilon}$
maps of a compact interval $I$ into itself, where $0<\epsilon\leq1$, and
assume
\[
  0<r_-\leq |f_i'(x)|\leq r_+<1
  \qquad(i\in\mathcal A,\ x\in I).
\]
Let $K$ be the non-singleton attractor, let
$\Sigma=\mathcal A^{\mathbb N}$, and let $\pi:\Sigma\to K$ be the coding
map. We allow arbitrary overlaps. Let $\nu$ be the invariant Gibbs measure
of a real symbolic H\"older potential, and put $\mu=\pi_*\nu$.
The potential is allowed to depend on the full symbolic coding; it need
not descend to a function on $K$.

After normalization, write $\mathcal L_\varphi1=1$, and define
\[
 \psi(\omega)=-\log\bigl|f_{\omega_1}'(\pi\sigma\omega)\bigr|,
 \qquad Q_t=\mathcal L_{\varphi+it\psi}.
\]
Aperiodicity \AP\ rules out a common phase for the twisted branches,
up to a symbolic coboundary. In this setting it implies
$\widehat\mu(\xi)\to0$ as $|\xi|\to\infty$
\cite[Theorem~2.2]{ChishtiI}, extending the Bernoulli result of
\cite{ARHW}. The proof there fixes a bounded interval of transfer
frequencies before letting $|\xi|$ tend to infinity. To obtain a power
rate we ask how much cancellation persists when that interval grows
exponentially with the length of the word.

\paragraph{An averaged window criterion.}
For a word $w$, let
\[
 \nu_w=(\sigma^{|w|})_*
          \frac{\nu|_{[w]}}{\nu([w])},\qquad \mu_w=\pi_*\nu_w.
\]
By \cite[Lemma~3.4]{ChishtiI}, we may fix $d>0$ such that
$\mu_w(B(x,r))\leq C r^d$ uniformly in $w$ and $x$. Define
\[
 \mathcal A_n(T)=\int_{-T}^{T}\|Q_t^n1\|_{L^1(\nu)}\,dt.
\]
Our averaged window condition (AW) is
\[
 \mathcal A_n(e^{bn})\leq C e^{\kappa n}
 \quad(n\geq1),\qquad b>0,\quad 0\leq\kappa<bd.
\]
We prove that (AW) implies polynomial Fourier decay. This criterion uses
the constant input $1$, an $L^1(\nu)$ norm, and integration in frequency.
A uniform twisted operator estimate is one way to establish it, but is
not part of its definition. The proof of this implication does not require
(AP) once (AW) is imposed.

\paragraph{Geometric-scale non-integrability.}
For a word $w$, put $R(w)=\sup_I|f_w'|$, and write
$\tau_{a,b}=\log|f_a'|-\log|f_b'|$.
Our geometric-scale condition (GNI) requires a word $p$, a constant
$\delta>0$, and an unbounded set $\mathcal N\subset\mathbb N$ such that
\[
 \forall N\in\mathcal N\ \forall w\ \exists a,b\in\mathcal A^N:
 \quad \operatorname{osc}(\tau_{a,b};f_{pw}(K))
                  \geq\delta R(pw)^\epsilon.
\]
The branch pair may depend on the cylinder and on $N$. The condition
tests oscillation on the attractor at the actual contraction scale.
It does not ask for differentiability of the logarithmic derivative,
an all-pairs lower bound, or a pair of branches fixed across all cylinders.
From (GNI) we obtain high-frequency estimates on a symbolic Lipschitz space,
including an operator bound of the form
\[
 \|Q_t^n\|_{\mathcal B\to\mathcal B}
       \leq C|t|^M e^{-cn}\qquad(|t|\geq t_0).
\]
Consequently (GNI) implies (AW), polynomial Fourier decay, and (AP).
The geometric theorem therefore applies to every real symbolic H\"older
potential, without requiring its exponent to match $\epsilon$.

\subsection{From geometric oscillation to Fourier decay}

Following the decomposition and linearization strategy of \cite{ARHW},
we split a history into an outer word and an inner word. The inner
word is stopped when its image is small enough to linearize the outer
map, yet large enough to retain oscillation at the spatial frequency
$\xi$. Exact Gibbs conditioning lets us average over outer words
without assuming independence. The resulting test involves $Q_t^n\one$,
and \AW\ controls its integral over the required range of $t$.

The high-frequency part follows the cone and damping strategy of
Dolgopyat \cite{Dol}, with cylinder scales determined by $R(w)$.
The contribution is the realization of this strategy from (GNI) for the
geometric derivative cocycle, together with the averaged-window reduction;
the underlying cancellation method is not new.

We construct rough overlapping systems satisfying (GNI). We also give
an aperiodic affine example with polynomial Fourier decay for which
both (GNI) and (AW) fail. Thus neither condition is necessary for
polynomial decay. We do not deduce a quantitative rate from (AP) alone.

\paragraph{How much saving is needed?}
The threshold $\kappa<bd$ comes from estimating Fourier energy.
There is a second route. For a typical future consider two independent
pasts drawn from its conditional distribution. What is the probability
that their logarithmic scales agree to accuracy $e^{-bn}$?
Proposition~\ref{wide:pairs} identifies exponential smallness of this
probability, averaged over the future, with
\[
  \mathcal A_n(e^{bn})\ll e^{\kappa n},\qquad 0\le\kappa<b.
\]
By Corollary~\ref{wide:windows} this weaker hypothesis already implies
a power rate, uniformly over conditional projections. We call it
$\mathrm{(AW^+)}$. The proof uses the sparsity of large Fourier
coefficients of normalized cylinder images. We retain both arguments:
the first supplies a formula for the exponent, while the second
explains the qualitative threshold for this method.

\paragraph{Organization.}
Sections~\ref{sec:scales}--\ref{sec:fourierproof} prove
Theorem~\ref{thm:averaged} by conditioning, linearization and Fourier
energy. Section~\ref{sec:operatorinputs} gives two ways to verify \AW.
Section~\ref{wide:sec} treats the wider window and its two-history
interpretation. Section~\ref{sec:cone} proves the operator estimate
from \GNI, completing the proof of Theorem~\ref{thm:geometric}.
Section~\ref{sec:temporalA} gives practical tests for \GNI.
Sections~\ref{sec:examples}--\ref{sec:necessity} give examples and
show why neither \GNI\ nor \AW\ is necessary for power decay.

\section{Setting and principal statements}\label{sec:setting}

\subsection{The IFS, the Gibbs measure, and aperiodicity}

An affine change of coordinates allows us to take \(I=[0,1]\).
Let \(\A=\{1,\ldots,k\}\), \(k\geq2\), and
\(\Phi=\{f_i:I\to I:i\in\A\}\). Throughout,
\begin{equation}\label{eq:standing}
 0<r_-\leq |f_i'(x)|\leq r_+<1,\qquad
 f_i'\in C^\varepsilon(I),\qquad 0<\varepsilon\leq1.
\end{equation}
Here \(C^{1+\varepsilon}\) means a continuously differentiable map with
\(\varepsilon\)-H\"older derivative; the endpoint \(\varepsilon=1\) can be
read as \(C^{1,1}\). Thus no second derivative is needed even at that endpoint.
Assume the attractor \(K\) is not a singleton. Put
\[
 D=-\log r_+>0,\qquad D'=-\log r_-.
\]
Let \(\Sigma=\A^{\N}\), with left shift \(\sigma\) and coding map \(\pi\).
For a finite word \(w=w_1\cdots w_n\), write
\[
 f_w=f_{w_1}\circ\cdots\circ f_{w_n},\qquad
 C_w=\{\omega:\omega_1\cdots\omega_n=w\},\qquad
 \varphi_n=\sum_{j=0}^{n-1}\varphi\circ\sigma^j.
\]
The empty word is allowed, with \(f_\varnothing=\mathrm{id}\).

Start with an arbitrary real symbolic H\"older potential \(\varphi_0\).
After Ruelle normalization, write the potential as \(\varphi\), so that
\begin{equation}\label{eq:normalization}
 \LL_\varphi h(\omega)=\sum_{i\in\A}e^{\varphi(i\omega)}h(i\omega),
 \qquad \LL_\varphi\one=\one,\qquad \LL_\varphi^*\nu=\nu.
\end{equation}
The measure \(\nu\) is the invariant equilibrium/Gibbs measure, not an arbitrary
non-invariant measure merely comparable to it.
We study
\[
 \mu=\pi_*\nu,\qquad
 \widehat\mu(\xi)=\int e^{2\pi i\xi x}\dd\mu(x).
\]
Here is the normalization calculation. By the Ruelle--Perron--Frobenius theorem
\cite[Theorem 2.2]{PP}, choose \(h_0>0\) and a probability \(m_0\) such that
\[
 \LL_{\varphi_0}h_0=e^{P(\varphi_0)}h_0,
 \qquad \LL_{\varphi_0}^*m_0=e^{P(\varphi_0)}m_0,
 \qquad \int h_0\,dm_0=1.
\]
Set
\[
 \varphi=\varphi_0+\log h_0-\log h_0\circ\sigma-P(\varphi_0),
 \qquad d\nu=h_0\,dm_0.
\]
Then, for every continuous \(F\),
\[
 \LL_\varphi F
 =e^{-P(\varphi_0)}h_0^{-1}\LL_{\varphi_0}(h_0F),
 \qquad
 \int\LL_\varphi F\,d\nu
 =e^{-P(\varphi_0)}\int\LL_{\varphi_0}(h_0F)\,dm_0
 =\int F\,d\nu.
\]
Putting \(F=1\) in the operator identity gives \(\LL_\varphi1=1\).
Also \(\LL_\varphi(F\circ\sigma)=F\), so the invariance of \(\nu\) under
\(\LL_\varphi^*\) implies its shift invariance. The coboundary change of potential
does not change integrals against shift-invariant probabilities and subtracts
only the constant pressure; hence its invariant equilibrium measure is unchanged.
Because there are at least two branches and every branch weight is positive,
\(e^{\varphi(i\omega)}<1\) for all \(i,\omega\). Compactness gives
\(\sup\varphi<0\). Positivity of \(h_0\), compactness, and its H\"older regularity
also show that the normalized potential is symbolic H\"older.

Define the derivative roof and its sums by
\begin{equation}\label{eq:roof}
 \psi(\omega)=-\log|f_{\omega_1}'(\pi(\sigma\omega))|,\qquad
 S_n=\sum_{j=0}^{n-1}\psi\circ\sigma^j,\qquad
 \chi=\int\psi\dd\nu\in[D,D'].
\end{equation}
The chain rule gives the exact identity
\begin{equation}\label{eq:chain}
 S_n(v\omega)=-\log|f_v'(\pi\omega)|,\qquad |v|=n.
\end{equation}
For \(t\in\R\), set
\begin{equation}\label{eq:twist}
 Q_t=\LL_{\varphi+it\psi},\qquad
 Q_t^n h(\omega)=
 \sum_{|v|=n}e^{\varphi_n(v\omega)+itS_n(v\omega)}h(v\omega).
\end{equation}
Choose $\theta\in[r_+^\varepsilon,1)$ sufficiently close to one that
$\varphi$ is Lipschitz for the metric
$d_\theta(\omega,\eta)=\theta^{|\omega\wedge\eta|}$ off the diagonal,
where $\omega\wedge\eta$ is the longest common prefix. Set
\[
 \B=\Lip(\Sigma,d_\theta),\qquad
 \norm{h}_{\B}=\norm{h}_\infty+\Lip_\theta(h).
\]
The roof $\psi$ also belongs to $\B$: if two sequences agree on
$m\ge1$ symbols, their shifted tails code points at distance at most
$r_+^{m-1}$, so the roof values differ by $O(r_+^{\varepsilon(m-1)})$.

\begin{definition}[Derivative-cocycle aperiodicity]\label{def:AP}
We say that $\psi$ is \emph{aperiodic}, or satisfies \AP, if there
are no $t\in\R\setminus\{0\}$, $\lambda\in\mathbb S^1$ and symbolic
H\"older function $u:\Sigma\to\mathbb S^1$ such that
\begin{equation}\tag{AP}\label{eq:AP}
 e^{it\psi(i\omega)}u(i\omega)=\lambda u(\omega)
 \quad\text{for every }i\in\A,\ \omega\in\Sigma .
\end{equation}
\end{definition}

This is the condition \(\Lambda_c=\{0\}\) in \cite[(1), Theorem 1.1]{ARHW},
with \(c(i,\omega)=-\log|f_i'(\pi\omega)|\).
It must not be confused with the weaker terminology ``aperiodic self-similar
IFS'' used elsewhere in that paper. For a periodic point \(z\) of period \(n\),
an obstruction \eqref{eq:AP} forces
\[
 tS_n(z)-n\arg\lambda\in2\pi\Z.
\]
In particular the shift in the periodic-orbit condition depends on \(n\).
The freedom to choose $\lambda$ is essential: in the equivalent
additive formulation \cite[Proposition~4.7]{ChishtiI}, \AP\ excludes
roofs cohomologous to a function taking values in any translate
of a lattice. The transfer function is symbolic and need not descend
to $K$.

\subsection{A geometric sufficient condition}

Put
\begin{equation}\label{eq:wordscales}
 R(w)=\norm{f_w'}_\infty,\qquad
 \ell(w)=R(w)^\varepsilon,\qquad
 \tau_{a,b}(x)=\log|f_a'(x)|-\log|f_b'(x)|.
\end{equation}
Thus \(\ell(w)\), not \(r_+^{\varepsilon |w|}\), is our phase scale.

\begin{definition}[Geometric-scale non-integrability]\label{def:GNI}
We say that $\Phi$ satisfies \emph{geometric-scale non-integrability}
\GNI\ if there exist a finite word $p$, a constant $\delta>0$, and
an unbounded set $\mathcal N\subset\N$ such that
\begin{equation}\tag{GNI}\label{eq:GNI}
 \begin{gathered}
 \text{for every }N\in\mathcal N\text{ and every finite word }w,
 \text{ there exist }a,b\in\A^N\text{ with}\\
 \osc\bigl(\tau_{a,b};f_{pw}(K)\bigr)\geq\delta\,\ell(pw).
 \end{gathered}
\end{equation}
Here \(\osc(g;E)=\sup_{x,y\in E}|g(x)-g(y)|\).
\end{definition}

The word $p$ localizes the test. Within $f_p(K)$ the pair $a,b$
may depend on both $N$ and $w$, while $\delta$ is uniform. Only
the lengths in $\mathcal N$ need to be tested.

\begin{theorem}[Geometric Fourier-decay theorem]\label{thm:geometric}
Assume \eqref{eq:standing}, \(K\) is not a singleton, and \GNI.
For every invariant Gibbs measure \(\nu\) of a real symbolic H\"older potential,
there exist \(C<\infty\) and \(\alpha>0\) such that
\[
 |\widehat{\pi_*\nu}(\xi)|\leq C(1+|\xi|)^{-\alpha}
 \quad(\xi\in\R).
\]
No separation hypothesis or matching of the potential's H\"older exponent
with \(\varepsilon\) is required.
Moreover the proof shows that \GNI\ implies \AP; aperiodicity need not
be assumed separately.
\end{theorem}

The crucial operator assertion is proved in Section~\ref{sec:cone},
rather than assumed:
for a suitable symbolic Lipschitz space \(\B\), there are \(t_0,C,c>0\) with
\begin{equation}\label{eq:L2-main}
 \norm{Q_t^n h}_{L^2(\nu)}
 \leq C e^{-cn}\norm{h}_{\B}\qquad (|t|\geq t_0,\ n\geq1).
\end{equation}
A conventional polynomial-prefactor, uniform spectral estimate on \(\B\)
is also deduced there.

\subsection{A weaker averaged operator input}

For every word \(w\), define the tail conditional probabilities
\begin{equation}\label{eq:conditional}
 \nu_w=(\sigma^{|w|})_*
       \frac{\nu|_{C_w}}{\nu(C_w)},\qquad \mu_w=\pi_*\nu_w.
\end{equation}
To state the window condition, fix $d\in(0,1]$ and $C_F$ such that
\begin{equation}\label{eq:Frostman}
 \sup_w\sup_x\mu_w(B_r(x))\leq C_F r^d\qquad(r>0).
\end{equation}
Such an exponent exists even with overlaps \cite[Lemma~3.4]{ChishtiI}.
For $T>0$, put
\begin{equation}\label{eq:profile}
 \mathcal A_n(T)=\int_{-T}^{T}\norm{Q_t^n\one}_{L^1(\nu)}\dd t .
\end{equation}

\begin{hypothesis}[Averaged window condition]\label{hyp:AW}
For some \(b>0\), \(0\leq\kappa<bd\), and \(C_A<\infty\),
\begin{equation}\tag{AW}\label{eq:AW}
 \mathcal A_n(e^{bn})\leq C_A e^{\kappa n}\qquad(n\geq1).
\end{equation}
\end{hypothesis}

\begin{theorem}[Averaged transfer-operator criterion]\label{thm:averaged}
Assume \eqref{eq:standing}, \(K\) is not a singleton, and let \(\nu\) be a
H\"older equilibrium measure as above.
If \AW\ holds for an exponent \(d\) in \eqref{eq:Frostman}, then
\(\pi_*\nu\) has polynomial Fourier decay.
An explicit positive exponent is given in \eqref{eq:final-alpha}.
\end{theorem}

For example, it suffices that \(\mathcal A_n(e^{bn})\) be bounded by a polynomial
in \(n\), for some \(b>0\). More generally it suffices that
\[
 \limsup_{n\to\infty}\frac1n
 \log\bigl(1+\mathcal A_n(e^{bn})\bigr)<bd.
\]
This condition uses only the constant input \(\one\), an \(L^1(\nu)\) norm,
and an average over frequencies. It is weaker than a uniform operator gap.
Section~\ref{sec:necessity} proves that even \AW\ is not necessary for
polynomial Fourier decay.

Theorem~\ref{thm:averaged} does not require \AP: once \AW\ is given, the only large-deviation
estimate we need concerns the untwisted operator. In
Theorem~\ref{thm:geometric}, the high-frequency bound itself forces
\AP\ (Corollary~\ref{cor:finishgeo}).

\paragraph{Conventions for constants and frequencies.}
Unless a dependence is displayed, a constant \(C\) may depend on the fixed IFS,
the potential, and the chosen symbolic metric, but not on a word, an iteration
number, or a frequency. Its value may change between inequalities. Any auxiliary
parameters on which it is allowed to depend are fixed explicitly before its use.
The spatial Fourier frequency is \(\xi\). The variable \(t\) is dual to the
logarithmic contraction \(S_n\), and is the frequency in \(Q_t\).

\section{Choosing the scales and conditioning on the inner word}\label{sec:scales}

We begin the proof of Theorem~\ref{thm:averaged}. The outer word
will have length $n\asymp\log|\xi|$. We choose the inner word by
the contraction scale of its map, since its role is to control the error
in linearizing the outer map. After both contractions, the residual
frequency should be large enough for Fourier energy to offset the
loss $e^{\kappa n}$, but smaller than the bandwidth $e^{bn}$.

\paragraph{The residual frequency.}
Fix \(b,\kappa,d\) from \AW. Since \(\kappa<bd\), the open interval
\((\kappa/d,b)\) is nonempty. Choose, in this order,
\begin{equation}\label{eq:parameterchoice}
 \begin{gathered}
 \frac\kappa d<a<b,\qquad
 0<\zeta<\min\left\{\frac{a-\kappa/d}{2},\frac{b-a}{2},\frac\chi4\right\},\\
 H>\frac{a+\zeta}{\varepsilon\chi},\qquad B_*=(1+H)\chi+a.
 \end{gathered}
\end{equation}
For a concrete choice, one can take
\[
 a=\frac{b+\kappa/d}{2},\qquad
 \zeta=\min\left\{\frac{b-\kappa/d}{16},\frac\chi8\right\},\qquad
 H=1+\frac{2(a+\zeta)}{\varepsilon\chi}.
\]
All these numbers are fixed before \(\xi\) is chosen.
The letter \(H\) in this proof is a positive scalar controlling the depth of
the inner block; the envelope function denoted by \(H\) in Section~\ref{sec:cone}
is a different object.
For sufficiently large \(|\xi|\), define
\begin{equation}\label{eq:nchoice}
 n=\left\lfloor\frac{\log|\xi|}{B_*}\right\rfloor\geq1,
 \qquad u=H\chi n.
\end{equation}
Then
\[
 e^{B_*n}\leq|\xi|<e^{B_*}e^{B_*n}.
\]
In the estimates below, constants may depend on the fixed parameters
\(a,\zeta,H\), but not on \(n,\xi\), or the chosen words.
The effective frequency after a typical outer contraction and the inner
support scale is
\[
 |\xi|e^{-n\chi}e^{-H\chi n}\asymp e^{an}.
\]
Thus the inner block makes the map nearly affine without making the relevant
Fourier phase constant.

\paragraph{Stopping and conditioning.}
Stop the inner word at the first crossing of $e^{-u}$:
\[
 \mathcal W(u)=\{v:R(v)\le e^{-u}<R(v^-)\},
\]
where $v^-$ deletes the last symbol. Each tail has a unique such prefix,
and $|v|\ge u/D'$ for $v\in\mathcal W(u)$
\cite[Lemma~3.5]{ChishtiI}. Thus the cylinders $C_{wv}$ with
$|w|=n$ and $v\in\mathcal W(u)$ partition $\Sigma$. Setting
$a_{wv}=\nu(C_{wv})$ and conditioning on this partition
\cite[Lemma~3.3]{ChishtiI}, we obtain
\[
 \widehat\mu(\xi)=\sum_{w,v}a_{wv}
       \widehat{(f_w\circ f_v)_*\mu_{wv}}(\xi).
\]
Since the $a_{wv}$ sum to one, Cauchy--Schwarz gives
\begin{equation}\label{eq:fourier-jensen}
 |\widehat\mu(\xi)|^2
 \leq\sum_{\substack{|w|=n\\v\in\mathcal W(u)}}
 \nu(C_{wv})\left|\widehat{(f_w\circ f_v)_*\mu_{wv}}(\xi)\right|^2.
\end{equation}

The conditional law $\mu_{wv}$ still depends on $w$. By the
decoupling estimate of \cite[Lemma~3.2]{ChishtiI}, this dependence
is exponentially small in the length of the intervening word $v$:
\[
 \|\mu_{wv}-\mu_v\|_{\rm TV}
 \leq C\theta^{|v|}
 \leq C\exp\left(-\frac{H\chi|\log\theta|}{D'}n\right).
\]
The total variation norm here tests against functions of modulus at
most one. In particular it controls the difference of the two Fourier
coefficients after any common pushforward. Since
$\big||z|^2-|z'|^2\big|\le2|z-z'|$ on the unit disk, replacing
$\mu_{wv}$ by $\mu_v$ throughout \eqref{eq:fourier-jensen} costs at most
\begin{equation}\label{eq:error-memory}
 Ce^{-c_{\rm mem}n},\qquad c_{\rm mem}=\frac{H\chi|\log\theta|}{D'}>0.
\end{equation}
Define \(\rho_v=(f_v)_*\mu_v\). We have reached
\[
 |\widehat\mu(\xi)|^2
 \leq\sum_{w,v}\nu(C_{wv})|\widehat{(f_w)_*\rho_v}(\xi)|^2
       +Ce^{-c_{\rm mem}n}.
\]
The same inner law $\rho_v$ now works for every outer word $w$.
At our stopping scale, \cite[Lemma~3.5]{ChishtiI} gives
\begin{equation}\label{eq:rho-v}
 \supp\rho_v\subset f_v(K),\qquad
 \diam f_v(I)\leq e^{-H\chi n},\qquad
 \rho_v(B_r(x))\leq Ce^{dH\chi n}r^d.
\end{equation}

\section{Linearization at the coded tail}\label{sec:linearization}

For each cell $C_{wv}$, the derivative of $f_w$ at the coded
tail is exactly the quantity recorded by $S_n$. We use this point
as the center of linearization. It varies within the cell, but
\eqref{eq:rho-v} bounds the error uniformly there.

Put
\[
 \Omega_n=\{|S_n-n\chi|\leq\zeta n\},\qquad
 g_v(s)=|\widehat{\rho_v}(\xi e^{-s})|^2.
\]
For \(\omega\in C_{wv}\cap\Omega_n\), choose
\(y=\pi(\sigma^n\omega)\in f_v(K)\). For every \(x\in\supp\rho_v\), both
\(x,y\) lie in \(f_v(I)\), so \(|x-y|\leq e^{-H\chi n}\).
The relative Taylor estimate \cite[Lemma~3.1]{ChishtiI} and
\eqref{eq:chain} give
\[
 \sup_{x\in\supp\rho_v}
 |f_w(x)-f_w(y)-f_w'(y)(x-y)|
 \leq C e^{-S_n(\omega)}e^{-(1+\varepsilon)H\chi n}.
\]
For the affine map $A_y(x)=f_w(y)+f_w'(y)(x-y)$ we have
\[
 \widehat{(A_y)_*\rho_v}(\xi)
 =e^{2\pi i\xi[f_w(y)-f_w'(y)y]}
      \widehat{\rho_v}(\xi f_w'(y)).
\]
The prefactor has modulus one. If \(f_w'(y)<0\), reflection changes the
Fourier transform to its complex conjugate at the corresponding positive
frequency. In either case its squared modulus equals \(g_v(S_n(\omega))\).
Furthermore
\[
\begin{split}
 \left|\widehat{(f_w)_*\rho_v}(\xi)
       -\widehat{(A_y)_*\rho_v}(\xi)\right|
 &\leq\int 2\pi|\xi|\,|f_w(x)-A_y(x)|\,d\rho_v(x)\\
 &\leq C|\xi|e^{-S_n(\omega)}e^{-(1+\varepsilon)H\chi n}.
\end{split}
\]
Applying the squared-modulus inequality once more proves
\begin{equation}\label{eq:linearized}
 |\widehat{(f_w)_*\rho_v}(\xi)|^2
 \leq g_v(S_n(\omega))
     +C|\xi|e^{-S_n(\omega)}e^{-(1+\varepsilon)H\chi n}.
\end{equation}
The left side is constant on $C_{wv}$. Thus we can integrate the
right side over the good part of this cell even though the center
$y=\pi(\sigma^n\omega)$ varies with $\omega$.

On \(\Omega_n\), \(S_n\geq n\chi-\zeta n\), and therefore the error in
\eqref{eq:linearized} is at most
\[
 Ce^{B_*}e^{[(1+H)\chi+a-\chi+\zeta-(1+\varepsilon)H\chi]n}
 =Ce^{-[\varepsilon H\chi-a-\zeta]n}.
\]
Thus define
\begin{equation}\label{eq:error-linearization}
 c_{\rm lin}=\varepsilon H\chi-a-\zeta>0.
\end{equation}
On $\Omega_n^c$ the squared modulus is at most one. The untwisted
large-deviation bound \cite[Lemma~4.4]{ChishtiI} gives
$\nu(\Omega_n^c)\le Ce^{-c_{\rm LD}(\zeta)n}$ for some
$c_{\rm LD}(\zeta)>0$, without using \AP. Integrating
\eqref{eq:linearized} on the good parts and summing over cells gives
\begin{equation}\label{eq:reduce-g}
\begin{split}
 |\widehat\mu(\xi)|^2\leq{}&
 \mathbb E_\nu\left[
   \sum_{v\in\mathcal W(u)}g_v(S_n)1_{C_v}\circ\sigma^n\,1_{\Omega_n}\right]\\
 &+Ce^{-c_{\rm mem}n}+Ce^{-c_{\rm lin}n}
        +Ce^{-c_{\rm LD}(\zeta)n}.
\end{split}
\end{equation}
The sum over \(w\) disappeared because \(\sum_{|w|=n}1_{C_w}=1\).
In particular no replacement of a frozen derivative by \(S_n\) is necessary:
\(|f_w'(y)|=e^{-S_n(\omega)}\) was exact from the beginning.

\section{Fourier energy and the power exponent}\label{sec:fourierproof}

To finish the proof of Theorem~\ref{thm:averaged}, we test the law of
$S_n$ against a different function for each tail cylinder. At bandwidth
$T$, the averaged transfer term is controlled by the largest $L^1$
norm of these tests, while the smoothing error is controlled by their
largest Lipschitz constant divided by $T$.

\paragraph{Localizing the tests.}
Use the cutoff
\[
 \chi_n(s)=\max\left\{0,\min\left\{1,
           \frac{2\zeta n-|s-n\chi|}{\zeta n}\right\}\right\},
 \qquad G_v=\chi_n g_v.
\]
Then \(0\leq\chi_n\leq1\), it equals one on \([n\chi-\zeta n,n\chi+\zeta n]\),
it vanishes outside \([n\chi-2\zeta n,n\chi+2\zeta n]\), and
\(\Lip(\chi_n)\leq1/(\zeta n)\). Hence the expectation in
\eqref{eq:reduce-g} is at most
\(\mathbb E_\nu\sum_vG_v(S_n)1_{C_v}\circ\sigma^n\).

For the Lipschitz bound, use the identity
\[
 g_v(s)=\iint e^{2\pi i\xi e^{-s}(x-y)}\,d\rho_v(x)\,d\rho_v(y).
\]
Differentiation under the integral is legitimate on each bounded interval in
\(s\), since \(x,y\) range over a compact set. It gives
\[
 |g_v'(s)|\leq 2\pi|\xi|e^{-s}
                  \iint|x-y|\,d\rho_v(x)\,d\rho_v(y)
 \leq2\pi|\xi|e^{-s}e^{-H\chi n}.
\]
On the support of \(\chi_n\), \(s\geq n\chi-2\zeta n\), so
\[
 |g_v'(s)|\leq Ce^{[(1+H)\chi+a-\chi+2\zeta-H\chi]n}
 =Ce^{(a+2\zeta)n}.
\]
The product is absolutely continuous, and its derivative almost everywhere is
\(\chi_n'g_v+\chi_ng_v'\). Since \(|g_v|\leq1\), and the product vanishes at
the boundaries of the cutoff support, this bounds its global Lipschitz constant:
\begin{equation}\label{eq:Lip-G}
 \max_v\Lip(G_v)\leq(\zeta n)^{-1}+Ce^{(a+2\zeta)n}
 \leq C'e^{(a+2\zeta)n}.
\end{equation}

For the $L^1$ bound we use the logarithmic Fourier-energy estimate
\cite[Lemma~5.1]{ChishtiI} with the mass constant $Ce^{dH\chi n}$
from \eqref{eq:rho-v}. The upper endpoint of the log-scale interval
is $n\chi+2\zeta n$, so
\begin{equation}\label{eq:L1-G}
\begin{split}
 \|G_v\|_1
 &\leq\int_{n\chi-2\zeta n}^{n\chi+2\zeta n}
                      |\widehat{\rho_v}(\xi e^{-s})|^2\,ds\\
 &\leq Ce^{dH\chi n}
      \left(\frac{e^{n\chi+2\zeta n}}{|\xi|}\right)^d\\
 &\leq C e^{d[H\chi+\chi+2\zeta-(1+H)\chi-a]n}
 =C e^{-d(a-2\zeta)n}.
\end{split}
\end{equation}
For a related dilation average, see
\cite[Lemma~2.6 and \S4]{ARHW}. No pointwise decay is needed for
$\widehat{\rho_v}$.

\paragraph{Testing the partition.}
Apply \cite[Lemma~5.2]{ChishtiI} to the partition
$\{C_v:v\in\mathcal W(u)\}$ with $T=e^{bn}$. The key point is that
the partition is summed before taking a norm: at a fixed future
exactly one cylinder contributes. Thus the number of stopping words
does not enter the estimate. Using \AW, \eqref{eq:Lip-G} and
\eqref{eq:L1-G}, we obtain
\[
\begin{split}
 \mathbb E_\nu\sum_vG_v(S_n)1_{C_v}\circ\sigma^n
&\leq C\max_v\|G_v\|_1\,\mathcal A_n(T)
          +C T^{-1}\max_v\Lip(G_v)\\
 &\leq C e^{-d(a-2\zeta)n}\,e^{\kappa n}
             +C e^{(a+2\zeta)n}e^{-bn}\\
 &=C e^{-[d(a-2\zeta)-\kappa]n}
             +C e^{-[b-a-2\zeta]n}.
\end{split}
\]
The first exponent is positive because
\(2\zeta<a-\kappa/d\), and the second because \(2\zeta<b-a\).
Together with the three error terms in \eqref{eq:reduce-g}, this gives
\begin{equation}\label{eq:all-errors}
 |\widehat\mu(\xi)|^2\leq Ce^{-c_\star n},
\end{equation}
where
\begin{equation}\label{eq:cstar}
 c_\star=\min\left\{
 d(a-2\zeta)-\kappa,\ b-a-2\zeta,\
 \varepsilon H\chi-a-\zeta,\
 \frac{H\chi|\log\theta|}{D'},\ c_{\rm LD}(\zeta)
 \right\}>0.
\end{equation}
There are only five errors here; each has a constant independent of \(n,\xi\).
The dimension-dependent inequality \(\kappa<bd\) is exactly what allowed a
choice of \(a\) between \(\kappa/d\) and \(b\).

Since \(n\geq\log|\xi|/B_*-1\),
\[
 |\widehat\mu(\xi)|^2\leq Ce^{c_\star}|\xi|^{-c_\star/B_*},
 \qquad
 |\widehat\mu(\xi)|\leq C'|\xi|^{-c_\star/(2B_*)}.
\]
Thus the argument yields the admissible exponent
\begin{equation}\label{eq:final-alpha}
 \boxed{\displaystyle
 \alpha=\frac{c_\star}{2((1+H)\chi+a)}>0.}
\end{equation}
Enlarging the constant covers bounded \(\xi\), because every Fourier transform
of a probability has modulus at most one. This proves
Theorem~\ref{thm:averaged}.
\section{Two sufficient estimates for the averaged window}\label{sec:operatorinputs}

The proof used only the integral of $\|Q_t^n\one\|_1$. A uniform
estimate on the high-frequency part of the band suffices, but one
can also allow an exceptional set of frequencies.
\begin{corollary}[Standard gap as a sufficient input]\label{cor:gapAW}
Suppose, for some \(M\geq0\), \(c>0\), and \(|t|\geq t_0\),
\[
 \|Q_t^n1\|_{L^1(\nu)}\leq C(1+|t|)^M e^{-cn}.
\]
Then \AW\ holds with \(\kappa=0\) for every \(0<b<c/(M+1)\).
Under \AP, one in fact has \(\mathcal A_n(e^{bn})\leq Cn^{-1/2}\).
In particular either \eqref{eq:L2-main} or a uniform spectral gap with a
polynomial frequency prefactor implies polynomial Fourier decay.
\end{corollary}
\begin{proof}
The high-frequency portion of the integral is at most
\[
 Ce^{-cn}\int_0^{e^{bn}}(1+t)^M\,dt
 \leq C_b e^{-[c-(M+1)b]n}.
\]
The exponent is positive by the choice of \(b\). The remaining fixed interval
has integral at most \(2t_0\), by \(|Q_t^n1|\leq1\), so \AW\ holds with
\(\kappa=0\). Under \AP, the integral over the fixed interval is
$O(n^{-1/2})$ by \cite[Corollary~4.9]{ChishtiI}, applied at
$T=\max\{1,t_0\}$. The high-frequency contribution is exponentially
small, giving the sharper bound. Finally,
\(\|Q_t^n1\|_1\leq\|Q_t^n1\|_2\), so \eqref{eq:L2-main} is the case \(M=0\).
\end{proof}

\begin{corollary}[Exceptional frequencies are allowed]\label{cor:exceptional}
Fix \(b>0\). Suppose that for each \(n\), outside a measurable set
\(E_n\subset[-e^{bn},e^{bn}]\) of measure at most \(Ce^{\kappa n}\),
\[
 \|Q_t^n1\|_{L^1(\nu)}\leq Ce^{-cn}.
\]
If \(0\leq\kappa<bd\) and \(c>b(1-d)\), then \AW\ holds with some exponent
smaller than \(bd\), and the Fourier conclusion follows.
\end{corollary}
\begin{proof}
On \(E_n\), use \(\|Q_t^n1\|_1\leq1\); on its complement use the stated bound.
The two contributions give
\[
 \mathcal A_n(e^{bn})\leq Ce^{\kappa n}+2Ce^{bn}e^{-cn}
 \leq C'e^{\kappa' n},\qquad \kappa'=\max\{\kappa,b-c,0\}.
\]
The assumptions imply \(\kappa'<bd\), so this is \AW\ with \(\kappa'\).
A fixed compact frequency interval may be included in \(E_n\), by enlarging
its measure constant. Apply Theorem~\ref{thm:averaged}.
\end{proof}

\section{Conditional scales and the wider window}\label{wide:sec}

The bound using the mass exponent $d$ gives a useful explicit rate. For
existence of a rate there is a more flexible alternative. The key point
is that we only need to avoid the large Fourier coefficients of a
\emph{normalized conditional image}. We apply
\cite[Corollary 11.4 and Remark 11.5]{wide:K}; see also
\cite[Propositions~5.1--5.3 and Remark~1.16(a)]{fd-BKS}.
In their separated setting, rescaled conditional images and
non-concentration of derivative frequencies are combined with a spectral
gap. Here the stopping scale will depend on the outer word, and we
only ask for concentration bounds on average over symbolic futures.

Write $p_w(y)=\exp(\sum_{k=0}^{n-1}\varphi(\sigma^k(wy)))$ for the
normalized weight of $|w|=n$. Define the conditional scale law and its
concentration by
\begin{align}
 m_{n,y}&=\sum_{|w|=n}p_w(y)\delta_{S_n(wy)},&
 G_R(m)&=\sum_{j\in\Z}\sup_z m\big([j,j+1)\cap[z,z+1/R]\big).
 \label{wide:law}
\end{align}
The supremum is taken after conditioning on $y$. One can choose
a different short interval in each unit cell. A fixed mesh of width
$1/R$ gives the same test up to a factor of three.

\begin{theorem}[Conditional-scale criterion]\label{wide:criterion}
Let $2\le R_n\le e^{Bn}$ tend to infinity. If
$\int G_{R_n}(m_{n,y})\,d\nu(y)\ll R_n^{-\tau}$ for some $\tau>0$,
then for some $\delta,\lambda>0$,
\[
 \sup_u |\widehat{\mu_u}(\xi)|\ll R_n^{-\delta}
 \qquad(\log|\xi|\ge n/\lambda,\ n\text{ large}).
\]
Here $u$ ranges over all finite histories, including the empty history.
More generally, the same bound holds with an additional term $O(E_n)$
if $G$ is tested on measurable sublaws of $m_{n,y}$ with mean deleted
mass at most $E_n$.
\end{theorem}

\begin{proof}
Put $s_v=-\log R(v)$. We use the bounded distortion and scale
increment estimates of \cite[Lemma~3.1 and Corollary~3.7]{ChishtiI}:
\[
 0\le S_{|v|}(vy)-s_v\le C,\quad D\le s_{vi}-s_v\le D'+C,\quad
 e^{s_v}|f_v(x)-f_v(z)|\asymp |x-z|.
\]
In particular the last comparison is uniform in $v$.

Put $J_v(x)=e^{s_v}(f_v(x)-f_v(0))$ and $\zeta_v=(J_v)_*\mu_v$.
For every fixed $C_1\ge1$ and $\eta>0$, some $\sigma_0>0$ works
uniformly in $v$ and $R\ge2$: the set
\[
 \{t:|t|\le C_1 R,\ |\widehat{\zeta_v}(t)|>R^{-\sigma_0}\}
 \quad\text{is covered by } O_{\eta,C_1}(R^\eta)
 \text{ unit intervals}. 
\]
Here are the details needed to apply \cite[Definition 11.1, Corollary
11.4, Remark 11.5]{wide:K} on the real line with the identity projection.

Fix $0<\rho\le1$, $0<\eta'<1$, and stop at the first word $a$
with $R(a)\le\rho/2$. Then $R(a)\asymp\rho$ by the upper increment bound.
Retain the cells whose images $J_v f_a(K)$ meet
$B(x,\rho)\cap B(z,\eta'\rho)$. Each retained image lies in
$B(x,2\rho)$ since $\Lip J_v\le1$. Its conditional distribution is
$(J_v\circ f_a)_*\mu_{va}$, and the map has lower Lipschitz bound
$c\rho$ by distortion. Thus the conditional fraction in $B(z,\eta'\rho)$
is $O((\eta')^d)$ by \eqref{eq:Frostman}. Summing over the disjoint
symbolic cells, even if their images overlap, gives
\[
 \zeta_v(B(x,\rho)\cap B(z,\eta'\rho))
 \ll (\eta')^d\,\zeta_v(B(x,2\rho)).
\]
In dimension one every proper affine subspace is a point. This is
the cited weak affine non-concentration estimate at every scale,
without an exceptional set. The supports lie in $[-1,1]$; a fixed
rescaling if needed does not change the assertion (at larger bounded
radii use the uniform upper mass bound). The covering claim follows,
decreasing $\sigma_0$ if necessary.

Fix $R=R_n$, $\ell=\log|\xi|$ and a length-$n$ word $w$. Stop the next
word $v$ at the first crossing of $U_w=\ell-\log R-s_w$ by $s_v$.
Choose $\lambda$ small so that for all $w$, $U_w>0$ and
$R e^{-\varepsilon U_w}+\theta^{U_w/D'}\ll e^{-n}$.
On each cell $C_{wv}$ under $\nu_u$ the projected conditional law
is $(f_w\circ f_v)_*\mu_{uwv}$, by the same conditioning used in
Section~\ref{sec:scales}. Since $|v|\ge U_w/D'$, replacing $\mu_{uwv}$
by $\mu_v$ costs $O(e^{-n})$. As in Section~\ref{sec:linearization},
linearize $f_w$ at $\pi y$ for any $wy\in C_{wv}$. The phase error
is $O(|\xi|e^{-s_w-(1+\varepsilon)s_v})=O(e^{-n})$.
Thus the modulus of this cell's conditional coefficient is bounded by
\begin{equation}\label{wide:cell}
 \big|\widehat{\zeta_v}(\exp(\ell-S_n(wy)-s_v))\big|+O(e^{-n}).
\end{equation}
The sign is immaterial. The frequency is comparable to $R$ by the
bounded overshoot at the stopping time.
The cell coefficient is fixed, so we may integrate this pointwise
majorant against $\nu_u$. By \cite[Lemma~3.2]{ChishtiI},
$d\nu_u/d\nu=p_u/\nu(C_u)\asymp1$ uniformly in $u$. We can
therefore integrate the positive majorant against $\nu$ at bounded cost.

For fixed $y$ and $S_n(wy)\in[j,j+1)$, the possible $v$ are prefixes
of $y$ with $|s_v-(\ell-\log R-j)|\le C$. There are $O(1)$ by the
lower increment $D$. For each, the change from $s=S_n(wy)$ to
$\exp(\ell-s-s_v)$ has absolute derivative comparable to $R$.
The sparse set therefore costs $O(R^\eta)$ intervals of length $1/R$
per unit cell. Disintegrating over $y$ with the weights $p_w(y)$
\cite[Lemma~3.6]{ChishtiI} counts every word, including those that
share a scale. Charging the removed mass once yields
$O(E_n+e^{-n}+R^{-\sigma_0}+R^{\eta-\tau})$. Take $\eta=\tau/2$ and use $e^{-n}\le R^{-1/B}$.
\end{proof}

\begin{corollary}[Two wider windows]\label{wide:windows}
Each of the following suffices for the indicated conclusion, for some
$b>0$ and $0\le\kappa<b$:
\begin{align}
 \mathcal A_n(e^{bn})&\ll e^{\kappa n}
 &&\Longrightarrow\quad |\widehat\mu(\xi)|\ll(1+|\xi|)^{-\delta},
 \tag{AW$^+$}\label{wide:aw}\\
 \sqrt n\,\mathcal A_n(n^b)&\ll n^\kappa
 &&\Longrightarrow\quad |\widehat\mu(\xi)|\ll
 (\log(2+|\xi|))^{-\delta}.
 \tag{Log-AW$^+$}\label{wide:log}
\end{align}
Here $\delta>0$ need not be explicit. Both estimates hold uniformly
with $\mu$ replaced by $\mu_u$. Throughout, the superscript $+$ denotes
a \emph{larger admissible range}; it does not strengthen the assumption.
\end{corollary}
\begin{proof}
Centering the squared sinc kernel on a short interval gives
\[
 \sup_z m_{n,y}([z,z+1/R])
 \ll R^{-1}\int_{-R}^R |Q_t^n\one(y)|\,dt.
\]
Indeed the triangular Fourier weight $(1-|t|/R)_+/R$ has transform
$(\sin(Rs/2)/(Rs/2))^2$, bounded below near the origin.
In the exponential case sum over $O(n)$ unit cells. For $R=n^b$,
retain $|S_n-n\chi|\le\sqrt{Hn\log n}$, at mean cost $O(n^{-cH})$:
real Ruelle perturbation gives
$\int e^{u(S_n-n\chi)}d\nu\ll e^{Cnu^2}$ for small real $u$
\cite{PP}, followed by exponential Markov bounds. Bound each retained
cell by the full positive law. The two resulting bounds for the mean
of $G_R$ are $O(ne^{-(b-\kappa)n})$ and
$O(\sqrt{\log n}\,n^{\kappa-b})$, respectively.
Apply Theorem~\ref{wide:criterion} at $n=\lfloor\lambda\log|\xi|\rfloor$.
\end{proof}

\subsection{An exact two-history test}\label{wide:two}

Fix the future $x$. Draw $u,v$ independently with probabilities
$p_u(x),p_v(x)$ on words of length $n$; then average over $x\sim\nu$.
Let
\[
 C_n(r)=\int\sum_{u,v}p_u(x)p_v(x)
 \one_{\{|\tau_{u,v}(\pi x)|\le r\}}\,d\nu(x).
\]
The two words need only \emph{share their future}. They are not
successive blocks of an orbit.

\begin{proposition}\label{wide:pairs}
The enlarged exponential condition \eqref{wide:aw} is equivalent to
$C_n(e^{-bn})\ll e^{-cn}$ for some $b,c>0$. Equivalently there are
$C,c',\gamma>0$ for which
\[
 C_n(r)\le C(r^\gamma+e^{-c'n}),\qquad 0<r\le1 .
\]
In all these probability tests the conditional weights can be replaced
by the independent cylinder probabilities $P_u=\nu(C_u),P_v=\nu(C_v)$.
\end{proposition}
\begin{proof}
First, the nonnegative triangular kernel and $|Q_t^n\one|\le1$ give
$C_n(1/T)\ll\mathcal A_n(T)/T$. In the other direction
\[
 \left(\frac{\mathcal A_n(T)}{2T}\right)^2
 \le\frac1{2T}\int_{-T}^T\|Q_t^n\one\|_2^2\,dt
 \ll C_n(1/T).
\]
For the last step insert the Gaussian majorant $e^{1-t^2/T^2}$
and partition the scale line into intervals of length $1/T$. If
the conditional masses are $a_i$, the cost after integration is at
most $C\sum_{i,j} e^{-c(i-j)^2}a_i a_j\ll\sum_i a_i^2$, bounded by
the conditional collision probability. This proves equivalence at
fixed $b$ up to loss in the exponent.

To recover every radius, observe that $|Q_t h|\le\LL_\varphi|h|$
and $\LL_\varphi^*\nu=\nu$ imply $L^1(\nu)$ contraction. Thus
$\mathcal A_n(T)$ is nonincreasing in $n$. For $m\le n$ we have
$C_n(e^{-bm})\ll e^{-bm}\mathcal A_m(e^{bm})$.
Interpolate by monotonicity in $r$, using the $m=n$ bound at
smaller radii. Conversely take $r=e^{-bn}$ in the all-radius test.
Finally, the density comparison in the proof of
Theorem~\ref{wide:criterion} gives $p_u(y)\asymp P_u$ uniformly,
which justifies the change of weights.
\end{proof}

In particular a conditional log-scale law mostly supported on
$e^{o(n)}$ intervals of length $e^{-bn}$ cannot have a saving at
that bandwidth. By contrast, the test at polynomial bandwidth must
account for spreading over different unit intervals. Applying the
same unnormalized two-copy test at $n^{-b}$ alone would count ordinary
central-limit spreading as cancellation at a finer scale.

\section{A geometric-scale Dolgopyat argument}\label{sec:cone}

This section proves the high-frequency estimate from \GNI.
The cone/damping architecture follows \cite[Section 4]{Dol};
the geometric stopping partition and the two-metric cone below replace
the fixed symbolic scale in that argument.
In particular, the result of \cite{Dol} is not being applied to the
geometric roof without checking a translation of its hypotheses.

\subsection{Localization and the two regularity scales}

The Gibbs weights vary on the symbolic scale $d_\theta$, while
the phases vary on the geometric scale $\ell$. To compare them,
let $H_\psi$ be a common $\varepsilon$-H\"older constant for the
functions $\log|f_i'|$, and put
\[
 \lambda_{\rm g}=r_+^\varepsilon,\qquad
 B_\psi=\max\{1,H_\psi/(1-\lambda_{\rm g})\},\qquad L=e^{B_\psi}.
\]
With these constants the distortion estimate of
\cite[Lemma~3.1]{ChishtiI} gives
\begin{equation}\label{eq:logdist}
 \big|\log|f_w'(x)|-\log|f_w'(y)|\big|
      \le B_\psi |x-y|^\varepsilon .
\end{equation}
In particular $|f_w'|\ge L^{-1}R(w)$ on $I$. Applying this to
the outer factor in the chain rule gives
\begin{equation}\label{eq:product}
 L^{-1}R(u)R(v)\le R(uv)\le R(u)R(v).
\end{equation}

Define the geometric ultrametric
\begin{equation}\label{eq:gmetric}
 \gmet(\omega,\eta)=\ell(\omega\wedge\eta)\quad(\omega\ne\eta),
 \qquad \gmet(\omega,\omega)=0.
\end{equation}
To check the ultrametric inequality, the common prefix of \(\omega,\eta\)
has length at least the smaller of the common-prefix lengths of
\(\omega,\zeta\) and \(\zeta,\eta\), and agrees with that shorter prefix.
Since \(\ell(wi)\leq r_+^\varepsilon\ell(w)<\ell(w)\), this implies
\[
 \gmet(\omega,\eta)\leq
 \max\{\gmet(\omega,\zeta),\gmet(\zeta,\eta)\}.
\]
The metric separates distinct sequences even when their geometric codings coincide.
We have
\begin{equation}\label{eq:metrics}
 \gmet\leq d_\theta,\quad
 |\pi\omega-\pi\eta|^\varepsilon\leq\gmet(\omega,\eta),\quad
 \gmet(v\omega,v\eta)\leq\lambda_{\rm g}^{|v|}\gmet(\omega,\eta).
\end{equation}
For the first inequality, if \(m=|\omega\wedge\eta|\), then
\(R(\omega\wedge\eta)^\varepsilon\leq r_+^{\varepsilon m}\leq\theta^m\).
The middle inequality follows because both coded points lie in
\(f_{\omega\wedge\eta}(I)\), whose diameter is at most \(R(\omega\wedge\eta)\).
For the last inequality, the common prefix after prepending \(v\) is
\(v(\omega\wedge\eta)\); hence \eqref{eq:product} gives
\[
 \ell(v(\omega\wedge\eta))\leq R(v)^\varepsilon
     \ell(\omega\wedge\eta)
 \leq r_+^{\varepsilon |v|}\gmet(\omega,\eta).
\]

For the weights $p_v$ of Section~\ref{wide:sec} put
\[
 B_\varphi=\frac{\theta\,\Lip_\theta(\varphi)}{1-\theta}.
\]
For $|v|=n$ the bounds we need are
\begin{equation}\label{eq:branch-regularity}
 \begin{split}
 \sum_{|v|=n}p_v(\omega)&=1,\\
 |\log p_v(\omega)-\log p_v(\eta)|&\leq B_\varphi d_\theta(\omega,\eta),\\
 |S_n(v\omega)-S_n(v\eta)|&\leq B_\psi\gmet(\omega,\eta).
 \end{split}
\end{equation}
The first line is \(\LL_\varphi^n\one=\one\). For the second, prefixing gives
\[
 \begin{split}
 |\varphi_n(v\omega)-\varphi_n(v\eta)|
 &\leq\Lip_\theta(\varphi)\sum_{j=0}^{n-1}
       \theta^{n-j}d_\theta(\omega,\eta)\\
 &\leq\frac{\theta\Lip_\theta(\varphi)}{1-\theta}
       d_\theta(\omega,\eta).
 \end{split}
\]
For the third, apply \eqref{eq:chain}, then \eqref{eq:logdist}, then
\(|\pi\omega-\pi\eta|^\varepsilon\leq\gmet(\omega,\eta)\).
Notice that none of these constants grows with \(n\).

\begin{lemma}[Removing the localization word]\label{lem:localize}
It suffices to prove the operator theorem when \(p\) is empty in \GNI,
with possibly a smaller \(\delta\) and a translated unbounded set of lengths.
\end{lemma}
\begin{proof}
The chain rule gives
\[
 \log|f_{ap}'(x)|=\log|f_a'(f_p(x))|+\log|f_p'(x)|.
\]
Subtracting the corresponding formula for \(bp\), the last terms cancel:
\(\tau_{ap,bp}(x)=\tau_{a,b}(f_p(x))\).
For a given word \(w\), choose \(a,b\) from the original \GNI\ at length
\(N\in\mathcal N\). Since \(f_p(f_w(K))=f_{pw}(K)\),
\[
\begin{split}
 \osc(\tau_{ap,bp};f_w(K))
 &=\osc(\tau_{a,b};f_{pw}(K))\\
 &\geq\delta R(pw)^\varepsilon
 \geq\delta L^{-\varepsilon}R(p)^\varepsilon R(w)^\varepsilon.
\end{split}
\]
Thus the empty-localization version holds with
\(\delta'=\delta L^{-\varepsilon}R(p)^\varepsilon>0\) and admissible lengths
\(\mathcal N' =\{N+|p|:N\in\mathcal N\}\). This set is unbounded.
The operators themselves are unchanged, so it suffices to prove
the estimate in this form.
\end{proof}

Henceforth \(p\) is empty; reduce \(\delta\) to at most one.
For \(|t|\geq1\), define the metric
\begin{equation}\label{eq:mixedmetric}
 \dmet(\omega,\eta)=d_\theta(\omega,\eta)+|t|\gmet(\omega,\eta).
\end{equation}
It is a genuine metric, and
\begin{equation}\label{eq:mixedcontraction}
 \dmet(v\omega,v\eta)\leq\theta^{|v|}\dmet(\omega,\eta).
\end{equation}
The weight variation is controlled by \(B_\varphi d_\theta\);
the twisted phase variation is controlled by \(B_\psi|t|\gmet\).
The two terms in \eqref{eq:mixedmetric} must not be replaced by
\(|t|d_\theta\): that replacement would unnecessarily tie the potential's
regularity scale to the geometric phase scale.

Fix
\[
 C_0=e^{B_\varphi}(B_\varphi+B_\psi),\qquad
 q=16(1+B_\varphi+C_0),
\]
and choose
\begin{equation}\label{eq:kappasmall}
 0<\varkappa\leq
 \frac{1}{100(q+B_\varphi+B_\psi+1)}.
\end{equation}
Put
\[
 a_0=L^{-\varepsilon}r_-^\varepsilon\in(0,1),\qquad
 \Delta_0=\delta a_0\varkappa>0.
\]
Choose once and for all an admissible length \(N\in\mathcal N\) so large that
\begin{equation}\label{eq:Nchoice}
 \theta^N\leq\frac1{100q},\qquad
 16q\varkappa\theta^N\leq\frac{\Delta_0}{100}.
\end{equation}
This is where unboundedness of the admissible branch lengths is used.
Next choose \(M\geq1\) with
\begin{equation}\label{eq:Mchoice}
 2B_\psi\varkappa\lambda_{\rm g}^M\leq\frac{\Delta_0}{16},
 \qquad \lambda_{\rm g}=r_+^\varepsilon.
\end{equation}
All these choices precede the choice of the frequency. In particular the
operator block length \(N\) is fixed once and for all, not chosen as a function of
\(t\). A different pair of length-\(N\) branches may still be selected on each
base cylinder. After \(N,M\) have been fixed, the cutoff constant, the damping
parameter, and finally the threshold \(t_0\) will be chosen, in that order.

\subsection{The stopping partition and the cone}

For large \(|t|\), let
\begin{equation}\label{eq:phasepartition}
 \mathcal P_t=\left\{W:\ell(W)\leq\frac{\varkappa}{|t|}
                         <\ell(W^-)\right\}.
\end{equation}
Its cylinders form a finite partition. Since
$R(W)\ge L^{-1}r_- R(W^-)$ by \eqref{eq:product},
\begin{equation}\label{eq:phaseovershoot}
 \frac{a_0\varkappa}{|t|}<\ell(W)\leq\frac{\varkappa}{|t|}.
\end{equation}
Furthermore
\begin{equation}\label{eq:phaselength}
 \frac{\log(|t|/\varkappa)}{\varepsilon D'}
 \leq |W|\leq
 \frac{\log(|t|/\varkappa)}{\varepsilon D}+1.
\end{equation}
The first crossing satisfies
\(\ell(W)\ge (L^{-1}r_-)^\varepsilon\ell(W^-)
 >a_0\varkappa/|t|\), proving \eqref{eq:phaseovershoot}.
The inequalities
\(r_-^{\varepsilon|W|}\leq\ell(W)\leq r_+^{\varepsilon|W|}\),
and the failure of crossing at \(W^-\), prove \eqref{eq:phaselength}.
Thus \(\theta^{|W|}\leq (|t|/\varkappa)^{-\omega_0}\), where
\(\omega_0=|\log\theta|/(\varepsilon D')>0\).
It is enough to choose
\[
 t_0\geq\max\{1,\varkappa^{\,1-1/\omega_0}\}
\]
(and increase it if needed) to ensure \(\theta^{|W|}\leq\varkappa\) for every
\(W\in\mathcal P_t\), \(|t|\geq t_0\).
Then
\begin{equation}\label{eq:basediameter}
 \sup_{\omega,\eta\in C_W}\dmet(\omega,\eta)\leq2\varkappa.
\end{equation}

\begin{definition}[Mixed cone and domination]\label{def:cone}
Let \(\mathcal K_t\) be the positive continuous functions \(H\) with
\[
 |\log H(\omega)-\log H(\eta)|\leq q\,\dmet(\omega,\eta)
 \quad(\omega,\eta\in\Sigma).
\]
Write \(h\preceq_t H\) when \(H\in\mathcal K_t\), \(|h|\leq H\), and
\begin{equation}\label{eq:domination}
 |h(\omega)-h(\eta)|
 \leq q H(\eta)\dmet(\omega,\eta)
 \quad\text{whenever }\dmet(\omega,\eta)\leq1.
\end{equation}
\end{definition}
A cone function belongs to \(\B\). Indeed compactness gives finite
\(\norm{H}_\infty\), and the mean-value inequality for the exponential gives
\[
 |H(\omega)-H(\eta)|
 \leq\norm{H}_\infty |\log H(\omega)-\log H(\eta)|
 \leq q(1+|t|)\norm{H}_\infty d_\theta(\omega,\eta).
\]
A dominated function is also in \(\B\): use \eqref{eq:domination} when
\(\dmet\leq1\); otherwise \(d_\theta>1/(1+|t|)\) and
\(|h(\omega)-h(\eta)|\leq2\norm{H}_\infty\).
For an arbitrary nonzero \(h\in\B\), the constant
\(H=\norm{h}_\B\one\) is in the cone and satisfies
\[
 |h(\omega)-h(\eta)|\leq\Lip_\theta(h)d_\theta(\omega,\eta)
 \leq qH\dmet(\omega,\eta),
\]
so it is an admissible initial envelope.

A \emph{selector} consists of one length-\(N\) word \(v_W\) and one
length-\(M\) word \(\beta_W\) for each \(W\in\mathcal P_t\). Write
\[
 V_W=W\beta_W,\qquad
 E=\bigcup_{W\in\mathcal P_t}C_{v_W V_W},\qquad
 \chi_E=\one_E.
\]
The cylinders in this union are pairwise disjoint: the initial words have
the same length \(N\), and the base words \(W\) are prefix-free.

\begin{lemma}[Cutoff regularity]\label{lem:cutoff}
Every selector satisfies
\begin{equation}\label{eq:cutofflip}
 |\chi_E(\omega)-\chi_E(\eta)|\leq K_\chi\,\dmet(\omega,\eta),
 \quad
 K_\chi=\left(L^{-2\varepsilon}
 r_-^{\varepsilon(N+M)}a_0\varkappa\right)^{-1}.
\end{equation}
In particular \(K_\chi\) does not depend on \(t\) or the selector.
\end{lemma}
\begin{proof}
If the two indicator values are equal, the desired inequality is trivial.
Otherwise exchange the points if necessary and suppose \(\omega\in C_z\subset E\)
and \(\eta\notin E\), where \(z=v_WW\beta_W\) is one of the selected words.
The point \(\eta\) does not belong to \(C_z\). Hence \(\omega\wedge\eta\) is a
proper prefix of \(z\), and monotonicity of the word scales gives
\(\gmet(\omega,\eta)=\ell(\omega\wedge\eta)\geq\ell(z)\).
Twice using the lower product bound in \eqref{eq:product}, and then the
pointwise lower derivative bounds for words of lengths \(N,M\), gives
\[
\begin{split}
 \ell(z)
 &=R(v_WW\beta_W)^\varepsilon\\
 &\geq L^{-2\varepsilon}R(v_W)^\varepsilon
                  R(W)^\varepsilon R(\beta_W)^\varepsilon\\
 &\geq L^{-2\varepsilon}r_-^{\varepsilon(N+M)}\ell(W)\\
 &>L^{-2\varepsilon}r_-^{\varepsilon(N+M)}a_0\varkappa/|t|.
\end{split}
\]
Therefore \(\dmet(\omega,\eta)\geq|t|\gmet(\omega,\eta)>K_\chi^{-1}\), while
\(|\chi_E(\omega)-\chi_E(\eta)|=1\). This proves the estimate in the only
nontrivial case. Since \(N,M,L,r_-,a_0,\varkappa\) were chosen before \(t\),
the cutoff constant is uniform in the frequency and the selector.
\end{proof}

Set \(\alpha_0=\Delta_0/8\), and choose the damping parameter
\begin{equation}\label{eq:dampingchoice}
 0<\eta\leq
 \min\left\{\frac14,\frac{1-\cos\alpha_0}{16},\frac{q}{4K_\chi}\right\}.
\end{equation}
For a selector \(E\), define
\begin{equation}\label{eq:dampingoperator}
 P=\LL_\varphi^N,\qquad
 \mathcal N_E H=P\bigl((1-\eta\chi_E)H\bigr).
\end{equation}

\begin{lemma}[Cone invariance and local domination]\label{lem:cone-invariant}
For every selector, \(\mathcal N_E\mathcal K_t\subset\mathcal K_t\).
If \(h\preceq_t H\), then
\begin{equation}\label{eq:local-output}
 |Q_t^Nh(\omega)-Q_t^Nh(\eta')|
 \leq q\,(\mathcal N_EH)(\eta')\dmet(\omega,\eta')
 \quad\text{when }\dmet(\omega,\eta')\leq1.
\end{equation}
The separate pointwise inequality
\(|Q_t^Nh|\leq\mathcal N_EH\) will require a suitable choice of selector.
\end{lemma}
\begin{proof}\leavevmode
\paragraph{Preserving the positive cone.}
The function \(\log(1-\eta\chi_E)\) takes the values \(0\) and \(\log(1-\eta)\).
Since \(0<\eta\leq1/4\),
\[
 -\log(1-\eta)=\int_0^\eta\frac{ds}{1-s}
 \leq\frac{\eta}{1-\eta}\leq2\eta.
\]
Lemma~\ref{lem:cutoff} therefore gives its \(\dmet\)-Lipschitz constant at most
\(2\eta K_\chi\). If \(G=(1-\eta\chi_E)H\), then
\[
 |\log G(\omega)-\log G(\omega')|
 \leq(q+2\eta K_\chi)\dmet(\omega,\omega').
\]
For every length-\(N\) word \(v\), combine this with branch-weight regularity
and the contraction of the mixed metric:
\[
\begin{split}
 \log\frac{p_v(\omega)G(v\omega)}{p_v(\omega')G(v\omega')}
 &\leq B_\varphi d_\theta(\omega,\omega')
       +(q+2\eta K_\chi)\theta^N\dmet(\omega,\omega')\\
 &\leq[B_\varphi+(q+2\eta K_\chi)\theta^N]\dmet(\omega,\omega').
\end{split}
\]
The damping choice gives \(2\eta K_\chi\leq q/2\). The definitions of \(q,N\)
give \(B_\varphi\leq q/16\), \(\theta^N\leq1/(100q)\), and \(q\geq16\).
Consequently
\[
 B_\varphi+(q+2\eta K_\chi)\theta^N
 \leq q/16+3/200<q.
\]
All terms in the sum defining \(PG\) are positive. If each numerator is at
most the corresponding denominator times \(e^{q\dmet(\omega,\omega')}\),
the same is true of their sums. Interchanging \(\omega,\omega'\) gives the
reverse comparison. Hence \(PG=\mathcal N_EH\) belongs to the cone.

\paragraph{Preserving the local variation estimate for the complex function.}
Let \(d=\dmet(\omega,\omega')\leq1\), and write
\(A_v(\zeta)=p_v(\zeta)e^{itS_N(v\zeta)}\). Split
\[
\begin{split}
 Q_t^Nh(\omega)-Q_t^Nh(\omega')
 ={}&\sum_v A_v(\omega')[h(v\omega)-h(v\omega')]\\
 &+\sum_v[A_v(\omega)-A_v(\omega')]h(v\omega)=:I+II.
\end{split}
\]
Since \(\dmet(v\omega,v\omega')\leq\theta^Nd\leq1\), domination applies to
the prefixed pair. Summing its estimate with the weights at \(\omega'\),
\[
 |I|\leq q\theta^N d\sum_vp_v(\omega')H(v\omega')
       =q\theta^N d\,PH(\omega').
\]
For the second sum, use \eqref{eq:branch-regularity} together with
$|e^s-1|\le e^{|s|}|s|$ and $|e^{ix}-e^{iy}|\le|x-y|$ for real
$s,x,y$. This gives
\[
\begin{split}
 |A_v(\omega)-A_v(\omega')|
 &\leq p_v(\omega')
  [B_\varphi e^{B_\varphi}d_\theta(\omega,\omega')
              +B_\psi|t|\gmet(\omega,\omega')]\\
 &\leq C_0p_v(\omega')d.
\end{split}
\]
The cone bound also gives
\[
 |h(v\omega)|\leq H(v\omega)
 \leq e^{q\theta^Nd}H(v\omega')\leq e^{1/100}H(v\omega')<2H(v\omega').
\]
It follows that \(|II|\leq2C_0d\,PH(\omega')\).
Finally \(\mathcal N_EH\geq(1-\eta)PH\), so
\[
 |I|+|II|\leq
 \frac{q\theta^N+2C_0}{1-\eta}\,
       \mathcal N_EH(\omega')\,d.
\]
Here \(\theta^N\leq1/100\), \(2C_0\leq q/8\), and \(1-\eta\geq3/4\).
Thus the coefficient is at most
\(q(1/100+1/8)/(3/4)<q\), proving \eqref{eq:local-output}.
This argument proves only the variation part of domination for every selector;
the pointwise domination will be obtained by selecting where cancellation occurs.
\end{proof}

\subsection{Phase cancellation on a subcylinder}

\begin{lemma}[Selection of a damped branch]\label{lem:cancellation}
If \(h\preceq_t H\), then a selector \(E=E(h,H,t)\) can be chosen so that
\[
 |Q_t^Nh|\leq\mathcal N_EH
 \quad\text{pointwise on }\Sigma.
\]
Consequently \(Q_t^Nh\preceq_t\mathcal N_EH\).
\end{lemma}
\begin{proof}
Fix \(W\in\mathcal P_t\). At the already chosen length \(N\), \GNI\ supplies
two distinct words \(v_1,v_2\) with
\(\osc(\tau_{v_1,v_2};f_W(K))\geq\delta\ell(W)\).
For \(\omega\in C_W\), put
\[
 \begin{split}
 F_i(\omega)&=p_{v_i}(\omega)e^{itS_N(v_i\omega)}h(v_i\omega),\\
 G_i(\omega)&=p_{v_i}(\omega)H(v_i\omega),\\
 \Delta(\omega)&=t[S_N(v_1\omega)-S_N(v_2\omega)].
 \end{split}
\]
Because \(\pi(C_W)=f_W(K)\) and
\(S_N(v_1\omega)-S_N(v_2\omega)=-\tau_{v_1,v_2}(\pi\omega)\),
\begin{equation}\label{eq:phaseosc}
 \osc(\Delta;C_W)\geq|t|\delta\ell(W)>\delta a_0\varkappa=\Delta_0,
 \qquad
 \osc(\Delta;C_W)\leq2B_\psi\varkappa<1.
\end{equation}
The last strict inequality follows from \eqref{eq:kappasmall}.
For any two tails in \(C_W\), \eqref{eq:basediameter} and
\eqref{eq:mixedcontraction} give
\[
 \dmet(v_i\omega,v_i\omega')\leq2\varkappa\theta^N<1.
\]
The proof splits according to whether either input branch is already small
compared with its positive envelope.

\paragraph{Case 1: a small-amplitude branch.}
Suppose \(|h(v_i z)|\leq H(v_i z)/2\) for some \(i\) and \(z\in C_W\).
For every \(\omega\in C_W\), domination based at \(v_i z\) yields
\[
 |h(v_i\omega)|\leq |h(v_i z)|+2q\varkappa\theta^NH(v_i z)
 \leq(1/2+2q\varkappa\theta^N)H(v_i z).
\]
The cone comparison gives
\(H(v_i z)\leq e^{2q\varkappa\theta^N}H(v_i\omega)\).
Set \(x=2q\varkappa\theta^N\). Our choices give \(x\leq1/100\), so
\((1/2+x)e^x\leq(51/100)e^{1/100}<3/4\).
It follows that \(|F_i(\omega)|\leq3G_i(\omega)/4\) throughout \(C_W\).
The other branch satisfies \(|F_{3-i}|\leq G_{3-i}\); hence
\[
 |F_1+F_2|\leq G_1+G_2-\tfrac14G_i
 \leq G_1+G_2-\eta G_i.
\]
Choose any depth-\(M\) descendant \(V_W=W\beta_W\), and set \(v_W=v_i\).
The displayed estimate gives the required damping on that descendant.

\paragraph{Case 2: both amplitudes are non-small.}
Otherwise \(|h(v_i\omega)|>H(v_i\omega)/2\) for all \(\omega\in C_W\),
\(i=1,2\). In particular these branch functions never vanish there.
For \(\omega,\omega'\in C_W\), divide the domination estimate by
\(|h(v_i\omega')|\) to obtain
\[
 \left|\frac{h(v_i\omega)}{h(v_i\omega')}-1\right|
 \leq4q\varkappa\theta^N.
\]
This bound is less than \(1/2\). On the disk \(|z-1|<1/2\),
\(|\operatorname{Arg}z|\leq2|z-1|\), as follows by integrating the derivative
of the principal logarithm. Thus
\[
 \left|\operatorname{Arg}\frac{h(v_i\omega)}{h(v_i\omega')}\right|
 \leq8q\varkappa\theta^N.
\]
The sum of the two branch argument changes is at most
\(16q\varkappa\theta^N\leq\Delta_0/100\).

Let \(z_+,z_-\in C_W\) realize the maximum and minimum of the continuous
real function \(\Delta\). Such points exist because \(C_W\) is compact.
The ratio of the two relative phases \(F_1/F_2\) at these endpoints has
argument congruent modulo \(2\pi\) to
\[
 \Delta(z_+)-\Delta(z_-)+
 \operatorname{Arg}\frac{h(v_1z_+)}{h(v_1z_-)}-
 \operatorname{Arg}\frac{h(v_2z_+)}{h(v_2z_-)}.
\]
Its displayed real value is between \(99\Delta_0/100\) and
\(2B_\psi\varkappa+\Delta_0/100<\pi\). Thus the circular angular distance
between the relative phases at \(z_+,z_-\) is at least \(\Delta_0/2\).
By the triangle inequality for angular distance on the circle, at least one
endpoint \(z\) satisfies
\[
 \dist\bigl(\operatorname{Arg}(F_1(z)/F_2(z)),2\pi\Z\bigr)\geq\Delta_0/4.
\]
No intermediate-value assertion on a disconnected cylinder was used; two
endpoint values and circular distance suffice.

Let \(V_W=W\beta_W\) be the depth-\(M\) descendant containing \(z\).
For \(\omega\in C_{V_W}\), branch distortion and the upper product estimate give
\[
\begin{split}
 |\Delta(\omega)-\Delta(z)|
 &\leq2B_\psi|t|\ell(V_W)\\
 &\leq2B_\psi|t|\ell(W)\lambda_{\rm g}^M
 \leq2B_\psi\varkappa\lambda_{\rm g}^M\leq\Delta_0/16.
\end{split}
\]
The two input-argument changes contribute at most \(\Delta_0/100\).
Thus the angular separation of \(F_1,F_2\) on this entire descendant is at least
\[
 \Delta_0/4-\Delta_0/16-\Delta_0/100>\Delta_0/8=\alpha_0.
\]

\paragraph{Selecting the weighted amplitude to damp.}
For every \(\omega\in C_W\),
\[
 |\log G_i(\omega)-\log G_i(z)|
 \leq B_\varphi\theta^{|W|}+q\dmet(v_i\omega,v_i z)
 \leq B_\varphi\varkappa+2q\varkappa\theta^N<\log2.
\]
Indeed the last expression is at most \(\varkappa(B_\varphi+2q)\leq2/100\)
by \eqref{eq:kappasmall}. Choose \(i\) such that \(G_i(z)\leq G_{3-i}(z)\).
The factor-two comparisons imply \(G_i(\omega)\leq4G_{3-i}(\omega)\) on \(C_W\).
This comparison includes the positive weights \(p_{v_i}\).

On \(C_{V_W}\), write \(A=|F_1|\), \(B=|F_2|\), and let
\(\vartheta\in[\alpha_0,\pi]\) be their circular angular separation. The
identity \(|F_1+F_2|^2=A^2+B^2+2AB\cos\vartheta\) gives
\[
\begin{split}
 A+B-|F_1+F_2|
 &=\frac{2AB(1-\cos\vartheta)}{A+B+|F_1+F_2|}\\
 &\geq\frac{AB}{A+B}(1-\cos\alpha_0)
 \geq\frac{1-\cos\alpha_0}{2}\min\{A,B\}.
\end{split}
\]
The non-small-amplitude assumption says \(|F_j|\geq G_j/2\).
Since \(G_{3-i}\geq G_i/4\), it follows that
\(\min\{A,B\}\geq G_i/8\). Consequently
\[
 |F_1+F_2|
 \leq G_1+G_2-\frac{1-\cos\alpha_0}{16}G_i
 \leq G_1+G_2-\eta G_i.
\]
Set \(v_W=v_i\).

\paragraph{Assembling the selector.}
Make one of the preceding choices for each of the finitely many \(W\in\mathcal P_t\).
For a tail \(\omega\in C_W\), the indicator \(1_E(v\omega)\) can equal one
only when \(v=v_W\) and \(\omega\in C_{V_W}\). This follows because all selected
outer prefixes have length \(N\), and \(\mathcal P_t\) is prefix-free.
Outside \(C_{V_W}\) no branch is damped, so the usual triangle inequality
suffices. Inside it, the displayed two-branch cancellation supplies exactly
the subtraction \(\eta p_{v_W}H(v_W\omega)\). Adding the remaining branches
using \(|h|\leq H\) proves \(|Q_t^Nh|\leq\mathcal N_EH\) everywhere.
Lemma~\ref{lem:cone-invariant} supplies the cone and local-variation conditions,
so the full domination relation also holds.
\end{proof}

\subsection{A uniform \texorpdfstring{\(L^2\)}{L2} contraction, with the variance deficit included}

\begin{lemma}[Integrated contraction for every selector]\label{lem:L2cone}
There is \(\rho_2\in(0,1)\), independent of \(t\) and the selector, such that
\[
 \norm{\mathcal N_EH}_{L^2(\nu)}
 \leq\rho_2\norm{H}_{L^2(\nu)}
 \qquad(H\in\mathcal K_t).
\]
\end{lemma}
\begin{proof}
Write
\[
 P=\LL_\varphi^N,\qquad G=(1-\eta\chi_E)H,
 \qquad B=PG=\mathcal N_EH.
\]
These are real nonnegative functions, and \(H,G,B\) are strictly positive.
For each tail define
\[
 \mathcal V(\omega)
 =\sum_{|v|=N}p_v(\omega)[G(v\omega)-B(\omega)]^2,
 \qquad V=\int\mathcal V\,d\nu.
\]
Expanding the square, using \(\sum_vp_v=1\) and \(\sum_vp_vG(v\omega)=B(\omega)\),
gives \(\mathcal V=P(G^2)-B^2\). Since \(P^*\nu=\nu\), integration yields the
exact identity
\begin{equation}\label{eq:varianceidentity}
 \|G\|_2^2=\|B\|_2^2+V.
\end{equation}
We will use the nonnegative deficit \(V\) rather than discarding it in Jensen's
inequality.

Put
\[
 p_{\min}=e^{N\inf\varphi}>0,\qquad
 c_M=e^{-B_\varphi}\min_{|\beta|=M}\nu(C_\beta)>0,
 \qquad c_V=c_Me^{-4q\varkappa}>0.
\]
There are finitely many words of the fixed lengths \(N,M\), and all cylinder
probabilities are positive. Each branch weight satisfies \(p_v\geq p_{\min}\).
The kernel formula \cite[Lemma~3.2]{ChishtiI} and
\eqref{eq:branch-regularity} give $d\nu_W/d\nu\ge e^{-B_\varphi}$, so
\[
 \nu(C_{V_W})=\nu(C_W)\nu_W(C_{\beta_W})
 \geq c_M\nu(C_W).
\]
By Lemma~\ref{lem:cone-invariant}, \(B\) belongs to the cone. By
\eqref{eq:basediameter}, its values on \(C_W\) differ by at most
\(e^{2q\varkappa}\). Therefore
\begin{equation}\label{eq:mass-comparison}
\begin{split}
 \int_{C_{V_W}}B^2\,d\nu
 &\geq\nu(C_{V_W})(\inf_{C_W}B)^2\\
 &\geq c_Me^{-4q\varkappa}\nu(C_W)(\sup_{C_W}B)^2\\
 &\geq c_V\int_{C_W}B^2\,d\nu.
\end{split}
\end{equation}
Only comparisons within a base cylinder are used here.

The selected input cylinders are disjoint. Applying the invariant transfer
identity to their restrictions gives
\[
 \int_EG^2\,d\nu
 =\sum_{W\in\mathcal P_t}\int_{C_{V_W}}
          p_{v_W}(\omega)G(v_W\omega)^2\,d\nu(\omega).
\]
For real \(x,y\), the inequality \(y^2\leq2x^2+2(x-y)^2\) is equivalent to
\(x^2\geq y^2/2-(x-y)^2\). Apply it with
\(x=G(v_W\omega)\), \(y=B(\omega)\), and multiply by \(p_{v_W}(\omega)\):
\[
 p_{v_W}G(v_W\omega)^2
 \geq\tfrac12p_{\min}B(\omega)^2
       -p_{v_W}[G(v_W\omega)-B(\omega)]^2
 \geq\tfrac12p_{\min}B(\omega)^2-\mathcal V(\omega).
\]
The sets \(C_{V_W}\) are disjoint, so the sum of their variance integrals is
at most \(V\). Summing \eqref{eq:mass-comparison} over the partition \(C_W\)
therefore gives
\begin{equation}\label{eq:E-mass}
 \int_EG^2\,d\nu\geq\mathfrak a\|B\|_2^2-V,
 \qquad \mathfrak a=\tfrac12p_{\min}c_V>0.
\end{equation}
The right side may be negative; the inequality remains valid and that case
will be compensated by the positive variance term.

Set \(\tau_\eta=(1-\eta)^{-2}-1\). Since \(0<\eta\leq1/4\),
\(0<\tau_\eta\leq7/9<1\). Pointwise, \(G=H\) off \(E\), and
\(G=(1-\eta)H\) on \(E\), so
\(H^2=G^2+\tau_\eta1_EG^2\). Integrating and using both preceding identities,
\[
\begin{split}
 \|H\|_2^2
 &=\|B\|_2^2+V+\tau_\eta\int_EG^2\,d\nu\\
 &\geq(1+\tau_\eta\mathfrak a)\|B\|_2^2+(1-\tau_\eta)V\\
 &\geq(1+\tau_\eta\mathfrak a)\|B\|_2^2.
\end{split}
\]
Thus \(\rho_2=(1+\tau_\eta\mathfrak a)^{-1/2}\in(0,1)\) works.
All quantities defining \(\rho_2\) depend on the fixed choices made before
\(t\), not on \(t\), the selector, or \(H\).
The proof does not assume that \(E\) carries a fixed fraction of \(H^2\,d\nu\).
When the selected branch does not resemble the average, \(V\) records the
contraction caused by averaging itself.
\end{proof}

\subsection{Iteration and the high-frequency bounds}

\begin{theorem}[High-frequency transfer estimates from (GNI)]
\label{thm:operator}
Under \GNI, for every \(\theta<1\) as chosen above there exist
\(t_0,C,c_2,c_1>0\) and \(M_1<\infty\) such that
\begin{align}
 \norm{Q_t^n h}_{L^2(\nu)}
 &\leq C e^{-c_2n}\norm{h}_{\B},\label{eq:L2gap}\\
 \norm{Q_t^n}_{\B\to\B}
 &\leq C |t|^{M_1}e^{-c_1n}
 \qquad(|t|\geq t_0,\ n\geq1).\label{eq:fullgap}
\end{align}
These estimates do not assume \AP.
\end{theorem}
\begin{proof}\leavevmode
\paragraph{Iteration in the cone.}
If \(h=0\), both conclusions are immediate. Otherwise set
\(h_0=h\), \(H_0=\|h\|_\B1\), so \(h_0\preceq_tH_0\).
Inductively, Lemma~\ref{lem:cancellation} supplies a selector \(E_j\), and we put
\[
 h_{j+1}=Q_t^Nh_j,\qquad H_{j+1}=\mathcal N_{E_j}H_j.
\]
Lemmas~\ref{lem:cone-invariant} and \ref{lem:cancellation} show that
\(h_{j+1}\preceq_tH_{j+1}\). Lemma~\ref{lem:L2cone} gives
\[
 \|h_j\|_2\leq\|H_j\|_2\leq\rho_2^j\|H_0\|_2
 =\rho_2^j\|h\|_\B.
\]
For an arbitrary \(n\geq1\), write \(n=jN+r\), \(0\leq r<N\).
The $L^2(\nu)$ contraction in \cite[Lemma~3.6]{ChishtiI}
controls the remaining $r$ iterates, giving
\[
 \|Q_t^nh\|_2\leq\rho_2^{\lfloor n/N\rfloor}\|h\|_\B
 \leq\rho_2^{-1}e^{-c_2n}\|h\|_\B,
 \qquad c_2=-\frac{\log\rho_2}{N}>0.
\]
This proves \eqref{eq:L2gap}. There is no frequency-dependent prefactor in
this \(\B\to L^2\) estimate, because the initial envelope was the constant
\(\|h\|_\B\), not a frequency-inflated norm of \(h\).

\paragraph{From cone \(L^2\) control to a supremum bound.}
Let \(m_\varphi=-\inf\varphi>0\), and set
\(A_\varphi=m_\varphi/(\varepsilon D)>0\).
Integrating the conditional weight of $W\in\mathcal P_t$ and
using \eqref{eq:phaselength}, we obtain
\[
\begin{split}
 \nu(C_W)
 &=\int e^{\varphi_{|W|}(W\omega)}\,d\nu(\omega)
 \geq e^{-m_\varphi|W|}\\
 &\geq e^{-m_\varphi}
       (|t|/\varkappa)^{-m_\varphi/(\varepsilon D)}
 =c_{\rm cyl}|t|^{-A_\varphi},
 \quad c_{\rm cyl}=e^{-m_\varphi}\varkappa^{A_\varphi}>0.
\end{split}
\]
If \(H\in\mathcal K_t\), choose a point where \(H\) attains its supremum and
let \(C_W\) be its base cylinder. On that cylinder, the cone bound gives
\(H\geq e^{-2q\varkappa}\|H\|_\infty\). Therefore
\[
 \|H\|_2^2\geq\nu(C_W)e^{-4q\varkappa}\|H\|_\infty^2,
 \qquad
 \|H\|_\infty\leq c_{\rm cyl}^{-1/2}e^{2q\varkappa}
                         |t|^{A_\varphi/2}\|H\|_2.
\]
Apply this to \(H_j\), use \(|h_j|\leq H_j\), and use the sup-norm contraction
for the remainder \(Q_t^r\). It follows that
\begin{equation}\label{eq:gap-to-sup}
 \|Q_t^nh\|_\infty
 \leq C|t|^{A_\varphi/2}e^{-c_2n}\|h\|_\B.
\end{equation}
The polynomial loss is the cost of converting mass control to a pointwise
bound on cylinders whose probabilities can be small.

\paragraph{Recovering the Lipschitz norm.}
For \(n\geq3\), let \(n_1=\lfloor n/2\rfloor\), \(n_2=n-n_1\).
Apply the Doeblin--Fortet estimate \cite[Lemma~4.1]{ChishtiI}
to the last $n_2$ iterates and then to the first $n_1$:
\[
\begin{split}
 \Lip_\theta(Q_t^nh)
 &\leq\theta^{n_2}\Lip_\theta(Q_t^{n_1}h)
        +C(1+|t|)\|Q_t^{n_1}h\|_\infty\\
 &\leq\theta^n\Lip_\theta(h)
       +C(1+|t|)\theta^{n_2}\|h\|_\infty
       +C(1+|t|)|t|^{A_\varphi/2}e^{-c_2n_1}\|h\|_\B.
\end{split}
\]
Since \(|t|\geq1\), the last display and \eqref{eq:gap-to-sup} imply
\[
 \|Q_t^nh\|_\B
 \leq C|t|^{1+A_\varphi/2}
       \bigl(\theta^{n_2}+e^{-c_2n_1}\bigr)\|h\|_\B.
\]
For \(n\geq3\), \(n_1\geq n/3\) and \(n_2\geq n/2\).
Thus \eqref{eq:fullgap} holds with
\[
 M_1=1+A_\varphi/2,
 \qquad c_1=\frac13\min\{c_2,|\log\theta|\}>0.
\]
For \(n=1,2\), the Doeblin--Fortet estimate gives a bound
\(C(1+|t|)\); enlarging the constant covers these finitely many times as well.
Neither part of the proof has used \AP.
\end{proof}

\begin{corollary}[Aperiodicity and Fourier decay]\label{cor:finishgeo}
The geometric condition \GNI\ implies \AP.
It also implies \AW\ with \(\kappa=0\) for some \(b>0\).
Consequently Theorem~\ref{thm:geometric} holds.
\end{corollary}
\begin{proof}\leavevmode
\paragraph{Aperiodicity follows from the operator theorem.}
Suppose there were an obstruction \(t\ne0,u,\lambda\) to \AP.
The function \(u\) is symbolic H\"older, but need not belong to the originally
chosen \(\B\). Choose \(\theta'\in(0,1)\) sufficiently close to one that
\(u,\varphi\in\Lip(d_{\theta'})\) and \(\theta'\geq r_+^\varepsilon\).
This change of metric leaves \GNI\ unchanged, and
Theorem~\ref{thm:operator} applies with that space and some threshold \(t_0'\).
For a positive integer \(j\), raising the obstruction equation to the \(j\)-th
power and summing its branch weights gives
\[
 Q_{jt}(u^j)(\omega)
 =\sum_i e^{\varphi(i\omega)}
       [e^{it\psi(i\omega)}u(i\omega)]^j
 =\lambda^ju(\omega)^j.
\]
Also \(u^j\in\Lip(d_{\theta'})\), since
\(|z^j-w^j|\leq j|z-w|\) for \(|z|=|w|=1\).
First fix \(j\) with \(|jt|\geq t_0'\), and then let the iteration number
\(n\to\infty\). The high-frequency bound gives
\[
 1=\|\lambda^{jn}u^j\|_{L^2(\nu)}
   =\|Q_{jt}^n(u^j)\|_2
 \leq Ce^{-c_2n}\|u^j\|_{\Lip(d_{\theta'})},
\]
a contradiction. The order of choices matters: \(j\) is fixed before taking
\(n\to\infty\).

\paragraph{The averaged window condition.}
Use \eqref{eq:L2gap} with \(h=1\), whose \(\B\)-norm is one.
As \(\nu\) is a probability, Cauchy--Schwarz gives
\(\|Q_t^n1\|_1\leq\|Q_t^n1\|_2\leq Ce^{-c_2n}\)
for \(|t|\geq t_0\). Fix \(b\in(0,c_2)\). The integral over
\(t_0\leq|t|\leq e^{bn}\) is at most \(2Ce^{(b-c_2)n}\).
The remaining integral over \(|t|\leq t_0\) is at most \(2t_0\), using
\(|Q_t^n1|\leq1\). If \(e^{bn}<t_0\), the latter estimate covers the whole
window. Thus \(\mathcal A_n(e^{bn})\leq C'\) for every \(n\), which is \AW\
with \(\kappa=0<bd\). Applying Theorem~\ref{thm:averaged} proves
Theorem~\ref{thm:geometric}.
\end{proof}

\section{Temporal distance and practical tests for (GNI)}\label{sec:temporalA}

\subsection{The exact IFS temporal-distance formula}

Let \(\underline a=(\ldots,a_{-2},a_{-1})\) and
\(\underline b=(\ldots,b_{-2},b_{-1})\) be two left-infinite pasts.
Their most recent \(n\) letters form the words
\(a^{(n)}=a_{-n}\cdots a_{-1}\) and
\(b^{(n)}=b_{-n}\cdots b_{-1}\).
The older letters are added on the \emph{outside} of the compositions.
Define
\[
 \mathcal T_n(x,y)=
 \tau_{a^{(n)},b^{(n)}}(x)-\tau_{a^{(n)},b^{(n)}}(y).
\]

\begin{lemma}[Infinite-past temporal distance]\label{lem:temporal}
The sequence \(\mathcal T_n\) converges uniformly on \(I\times I\) to
\(\mathcal T_{\underline a,\underline b}\), and
\begin{equation}\label{eq:temporal-tail}
 |\mathcal T_{\underline a,\underline b}(x,y)-\mathcal T_n(x,y)|
 \leq C\lambda_{\rm g}^n|x-y|^\varepsilon .
\end{equation}
Up to the sign coming from \(\psi=-\log|f'|\), this is the temporal distance
of \cite[Section 2]{Dol}.
On coded points \(x=\pi\omega,y=\pi\eta\), its four-point symbolic value
is unchanged by adding a symbolic H\"older coboundary to the roof.
The extension to all of \(I\times I\) is geometric notation; an arbitrary
symbolic coboundary need not descend to \(I\).
\end{lemma}
\begin{proof}
Let \(a_{-n-1}\) be the additional older letter when passing from \(a^{(n)}\)
to \(a^{(n+1)}\). The chain rule gives
\[
 \log|f_{a^{(n+1)}}'(x)|
 =\log|f_{a_{-n-1}}'(f_{a^{(n)}}(x))|
        +\log|f_{a^{(n)}}'(x)|.
\]
Subtract the equation at \(y\), and then subtract the corresponding
\(b\)-equation. The increment \(\mathcal T_{n+1}-\mathcal T_n\) is the sum
of two differences involving one-letter logarithmic derivatives.
Each such difference has modulus at most
\[
 H_\psi|f_{a^{(n)}}(x)-f_{a^{(n)}}(y)|^\varepsilon
 \leq H_\psi r_+^{\varepsilon n}|x-y|^\varepsilon
 =H_\psi\lambda_{\rm g}^n|x-y|^\varepsilon,
\]
with the same estimate for \(b^{(n)}\). Hence
\[
 |\mathcal T_{n+1}(x,y)-\mathcal T_n(x,y)|
 \leq2H_\psi\lambda_{\rm g}^n|x-y|^\varepsilon.
\]
The series of increments is uniformly summable on \(I\times I\).
It defines a uniform limit, and summing from \(n\) to infinity gives
\eqref{eq:temporal-tail} with \(C=2H_\psi/(1-\lambda_{\rm g})\).

For \(x=\pi\omega\), \(y=\pi\eta\), the chain rule gives the exact four-point
identity
\[
 \begin{split}
 &S_n(a^{(n)}\omega)-S_n(b^{(n)}\omega)
       -S_n(a^{(n)}\eta)+S_n(b^{(n)}\eta)\\
 &\hspace{3cm}=-\mathcal T_n(\pi\omega,\pi\eta).
 \end{split}
\]
Expanding the sums along the two fixed pasts produces, term by term, the
negative-time part of the temporal-distance series in \cite[Section 2]{Dol};
the positive-time terms cancel because paired sequences have equal futures.
This explains the sign convention and identifies the limit on coded points.

Now replace the roof by \(\psi+v-v\circ\sigma\), where \(v\) is symbolic
H\"older. The change in the first Birkhoff sum is
\(v(a^{(n)}\omega)-v(\omega)\), and similarly for the other three sums.
The four tail values cancel. The remaining change is
\[
 v(a^{(n)}\omega)-v(a^{(n)}\eta)
 -v(b^{(n)}\omega)+v(b^{(n)}\eta).
\]
For some \(\theta_v<1\), each difference has modulus at most
\(C_v\theta_v^n\), and therefore tends to zero.
This proves invariance of the limiting symbolic four-point value under a
H\"older coboundary. A general symbolic coboundary has no specified values
at points of \(I\) outside the coding construction; no such extension is
needed for this invariance statement.
\end{proof}

\begin{corollary}[An infinite-past sufficient condition]\label{cor:infinite}
Suppose there are two fixed pasts, a word \(p\), and \(\delta_\infty>0\) such
that for every word \(w\),
\[
 \sup_{x,y\in f_{pw}(K)}
 |\mathcal T_{\underline a,\underline b}(x,y)|
 \geq\delta_\infty\ell(pw).
\]
Then \GNI\ holds.
\end{corollary}
\begin{proof}
If \(x,y\in f_{pw}(K)\), then
\(|x-y|\leq\diam f_{pw}(I)\leq R(pw)\). Lemma~\ref{lem:temporal} therefore gives
\[
 \sup_{x,y\in f_{pw}(K)}
   |\mathcal T_{\underline a,\underline b}(x,y)-\mathcal T_n(x,y)|
 \leq C\lambda_{\rm g}^n\ell(pw).
\]
Choose \(n_0\) so that \(C\lambda_{\rm g}^{n_0}\leq\delta_\infty/2\).
For every \(n\geq n_0\) and every word \(w\),
\[
\begin{split}
 \osc(\tau_{a^{(n)},b^{(n)}};f_{pw}(K))
 &=\sup_{x,y\in f_{pw}(K)}|\mathcal T_n(x,y)|\\
 &\geq\sup_{x,y\in f_{pw}(K)}
          |\mathcal T_{\underline a,\underline b}(x,y)|
       -C\lambda_{\rm g}^n\ell(pw)\\
 &\geq\tfrac12\delta_\infty\ell(pw).
\end{split}
\]
Thus \GNI\ holds with \(\mathcal N=\{n:n\geq n_0\}\),
\(\delta=\delta_\infty/2\), and the finite truncations of the given pasts.
The error estimate is relative to the same cylinder scale as the lower bound,
so \(n_0\) is uniform in \(w\).
\end{proof}

This corollary gives a geometric version of Dolgopyat's temporal-distance
condition \cite{Dol}. We choose the frequency cylinders so that
\(\ell(W)\asymp |t|^{-1}\) and use the mixed metric \eqref{eq:mixedmetric}
to control the variation of the Gibbs weights at this scale.
The corollary does not imply that every \(C^{1+\varepsilon}\) IFS
satisfies Dolgopyat's SNI condition for a fixed symbolic metric.

\subsection{Lengthening a finite pair}

\begin{lemma}[Outer padding]\label{lem:padding}
Suppose a pair \(a,b\) of length \(n_0\) satisfies
\[
 \osc(\tau_{a,b};f_{pw}(K))\geq\delta_1\ell(pw)
 \quad\text{for every }w,
\]
with \(\delta_1>2B_\psi\lambda_{\rm g}^{n_0}\).
Then \GNI\ holds with
\(\delta=\delta_1-2B_\psi\lambda_{\rm g}^{n_0}>0\).
\end{lemma}
\begin{proof}
For a common outer prefix \(u\), the chain rule yields
\[
 \tau_{ua,ub}(x)=\tau_{a,b}(x)+P_u(x),\qquad
 P_u(x)=\log|f_u'(f_a(x))|-\log|f_u'(f_b(x))|.
\]
Applying \eqref{eq:logdist} to $f_u$ gives, uniformly in the
length of the prefix,
\[
\begin{split}
 |P_u(x)-P_u(y)|
 &\leq B_\psi|f_a(x)-f_a(y)|^\varepsilon
       +B_\psi|f_b(x)-f_b(y)|^\varepsilon\\
 &\leq B_\psi[R(a)^\varepsilon+R(b)^\varepsilon]|x-y|^\varepsilon\\
 &\leq2B_\psi\lambda_{\rm g}^{n_0}|x-y|^\varepsilon.
\end{split}
\]
For \(x,y\in f_{pw}(K)\), their distance is at most \(R(pw)\). Consequently
\(\osc(P_u;f_{pw}(K))\leq2B_\psi\lambda_{\rm g}^{n_0}\ell(pw)\).
For real functions \(F,G\) on a set \(E\),
\(\osc(F+G;E)\geq\osc(F;E)-\osc(G;E)\), because the triangle inequality
applies to each difference and then to its supremum. Therefore
\[
 \osc(\tau_{ua,ub};f_{pw}(K))
 \geq(\delta_1-2B_\psi\lambda_{\rm g}^{n_0})\ell(pw)
 =\delta\ell(pw).
\]
The assumed numerical inequality ensures \(\delta>0\). Given any
\(N\geq n_0\), choose \(|u|=N-n_0\). Then \(ua,ub\) are length-\(N\) words,
so all lengths at least \(n_0\) are admissible for \GNI.
\end{proof}

\begin{remark}[Affine padding]
If a common outer prefix is affine, then \(P_u=0\).
In particular, in an IFS containing an affine branch, a single pair with
the displayed all-cylinder lower bound can be lengthened by iterates of
that branch without any numerical loss. This observation supplies the
examples in the next section.
\end{remark}

\begin{remark}[What regularity is actually being tested]
For a system known only to be \(C^{1+\varepsilon}\), \GNI\ asks for
oscillation at the maximal order allowed by its geometric
\(\varepsilon\)-H\"older bound.
It is a strong quantitative condition, not mere non-affinity.
A smoother IFS may instead be treated with a larger available derivative
H\"older exponent; for instance a \(C^2\) system can use exponent one.
The statement for general \(\varepsilon\) does not covertly require that
larger exponent, as the following genuinely rough example shows.
\end{remark}

\begin{proposition}[A finite list of temporal distances]\label{a:menu}
Condition \GNI\ is equivalent to the existence of a word $p$, $c>0$
and finitely many pairs of pasts $(\underline a_j,\underline b_j)$
such that for every word $w$,
\[
 \max_j\ \sup_{x,y\in f_{pw}(K)}
 |\mathcal T_{\underline a_j,\underline b_j}(x,y)|
       \ge c\,\ell(pw).
\]
\end{proposition}
\begin{proof}
Choose one admissible $N$ so large that the error coefficient in
\eqref{eq:temporal-tail} is below $\delta/2$. Extend every ordered pair
of words of that length to a pair of pasts in any way. On $f_{pw}(K)$
the error is at most $(\delta/2)\ell(pw)$, so this finite list works.
Conversely, truncate all the pairs at each sufficiently large common
length, with error coefficient below $c/2$. For each $w$ choose the
pair giving the maximum. These truncations witness \GNI.
\end{proof}
The order of the maximum and the cylinder quantifier is essential to
this formulation. The assertion makes no choice of a single winning
pair on all cylinders.

\paragraph{Why a single depth scale need not suffice.}
The comparison with \cite[\S2, (3)--(4)]{Dol} can be made explicit.
Consider
\[
 f_1(x)=x/3,\qquad f_2(x)=2x/3+1/3,\qquad
 f_3(x)=(e^x-1)/4.
\]
Here $K=I$, and $\tau_{1^{N-1}3,1^N}(x)=x+\text{constant}$
for every $N$. Thus \GNI\ holds at exponent one, by distortion.
On the other hand, if the roof is Lipschitz in $d_\theta$, evaluating
it at $3\,2^m1^\infty$ and $3\,2^m2^\infty$ forces
$(2/3)^m\ll\theta^{m+1}$, hence $\theta\ge2/3$.
Inside any fixed prefix $p$, the subcylinders $p1^m$ have diameter
$O_p(3^{-m})$ on the line. Every temporal difference on such a
cylinder is $O_p(3^{-m})$ uniformly in the pasts by distortion and
Lemma~\ref{lem:temporal}. This excludes a matching lower bound of
order $\theta^{|p|+m}$ on every subcylinder, even with a bounded
change in depth. The obstruction concerns this same-metric formulation;
it says nothing against the existence of a spectral gap. It is
precisely the reason for using the relative scale of the cylinder.

\subsection{A complex strip and the smooth UNI condition}

The use of a scaled norm and the reduction to a normalized real
potential are classical; see \cite[\S4, Lemmas~4.1--4.2]{Dol}.
For another geometric version of strong non-integrability, compare
Li--Zheng \cite[Definition~7.1, Theorem~6.2]{LiZheng}: their tiles
and visual metric belong to an expanding Thurston map. Our cylinders
belong to the coding, even where their projections overlap.

Baker--Sahlsten \cite[Theorem~1.1 and Remark~1.3]{fd-BS} prove a strip
estimate with Bernoulli weights and ask about Gibbs weights. We give
the corresponding estimate on the full symbolic shift. This distinction
matters under overlaps: the weights need not be functions of the coded
point. Our convention $\psi=-\log|f'|$ reverses the sign of their
complex parameter.

\begin{corollary}[A strip estimate for symbolic Gibbs weights]\label{cor:strip}
Assume \GNI\ and fix $\B$ as in Theorem~\ref{thm:operator}. For $|t|\ge1$
write $\|g\|_t=\|g\|_\infty+|t|^{-1}\Lip_\theta(g)$.
For every $\gamma>0$ there exist $s_0,c,C>0$ and $t_0\ge1$ such that
\[
 \big\|\LL_{\varphi+(s+it)\psi}^{\,n}g\big\|_t
 \le C |t|^\gamma e^{-cn}\|g\|_t
 \qquad (|s|\le s_0,\ |t|\ge t_0,\ n\ge1).
\]
In particular one may take $\gamma=1/2$.
\end{corollary}
\begin{proof}
For real $s$ near zero, let $\lambda(s)$ and $\Pi(s)$ denote the
leading eigenvalue and spectral projection of $\LL_{\varphi+s\psi}$.
By analytic perturbation \cite[Proposition~4.3]{ChishtiI}, the
eigenfunction $v_s=\Pi(s)\one$ converges in $\B$ to $v_0=\one$.
Thus $v_s$ is positive and $v_s,v_s^{-1}$ are uniformly bounded in
$\B$ on a sufficiently small closed interval about zero. Set
\[
\varphi_s=\varphi+s\psi+\log v_s-\log v_s\circ\sigma-\log\lambda(s),
 \qquad T_{s,t}=\LL_{\varphi_s+it\psi}.
\]
Then $\LL_{\varphi_s}\one=\one$ and
\[
 \LL_{\varphi+(s+it)\psi}^{\,n}g
=\lambda(s)^n v_s\,T_{s,t}^n(g/v_s).
\]
The potentials $\varphi_s$ are uniformly bounded in $\B$. Thus in
Section~\ref{sec:cone} we may use common upper bounds for $B_{\varphi_s}$
and $-\inf\varphi_s$, leaving the geometric data unchanged. This fixes
the same block and descendant lengths $N,M$ throughout. If
$\varphi_s\ge-A$, every branch weight of length $j$ is at least
$e^{-Aj}$, and so is the mass of its cylinder for the corresponding
invariant law, by integration. Hence both lower bounds in
Lemma~\ref{lem:L2cone} are uniform, as is the conversion to the supremum
norm. It follows from \eqref{eq:fullgap} that
$\|T_{s,t}^n\|_{\B\to\B}\le C |t|^{M_1}e^{-c_1 n}$ with common constants.

The Doeblin--Fortet estimate \cite[Lemma~4.1]{ChishtiI} for
the normalized potentials $\varphi_s$ is uniform in $s$, since
their symbolic Lipschitz norms are uniformly bounded. Together
with supremum contraction this gives $\|T_{s,t}^n\|_{t\to t}\ll1$.
Since $\|g\|_t\le\|g\|_\B\le |t|\|g\|_t$,
for $\beta=\min\{1,\gamma/(M_1+1)\}$ we obtain
\[
 \|T_{s,t}^n\|_{t\to t}
 \le C\min\{1,|t|^{M_1+1}e^{-c_1n}\}
 \le C |t|^\gamma e^{-\beta c_1n}.
\]
Multiplication by $v_s^{\pm1}$ is uniformly bounded in the scaled
norm by the product rule. Shrinking the interval so that
$|\log\lambda(s)|\le\beta c_1/2$ proves the claim.
\end{proof}

\begin{proposition}[Smooth UNI implies geometric oscillation]\label{prop:smoothUNI}
For a $C^2$ system satisfying the standing assumptions, the UNI
condition of \cite[(1.2)]{fd-BS} implies \GNI\ with $\varepsilon=1$.
\end{proposition}
\begin{proof}
By that condition, for each sufficiently large $N$ there are words
$a,b$ of length $N$ with $|\tau_{a,b}'|\ge c_0>0$ on $K$, where $c_0$
is independent of $N$. Fix $N$ first, so large that
\[
 2B_\psi r_+^N<\delta_1:=c_0\diam(K)/(2L).
\]
At a point of $K$, continuity gives a relative interval neighbourhood
on which $\tau_{a,b}'$ has constant sign and modulus at least $c_0/2$.
Take a sufficiently long prefix $p$ of a coding of that point so that
$f_p(I)$ lies in this neighbourhood. Thus for every $w$ we may apply
the mean value theorem on the whole convex hull of $f_{pw}(K)$, even
when $K$ is disconnected. Since $|f_{pw}'|\ge L^{-1}R(pw)$,
\[
 \osc(\tau_{a,b};f_{pw}(K))
 \ge (c_0/2)\diam f_{pw}(K)
 \ge \delta_1 R(pw).
\]
Lemma~\ref{lem:padding} finishes the proof.
\end{proof}

\section{Explicit overlapping \texorpdfstring{\(C^{1+\varepsilon}\)}{C1+epsilon} examples}
\label{sec:examples}

\begin{lemma}[An everywhere oscillating H\"older function]\label{lem:Weierstrass}
For each \(0<\varepsilon<1\), there is
\(w_\varepsilon\in C^\varepsilon([0,1])\) and \(c_\varepsilon>0\) such that
\begin{equation}\label{eq:roughfunction}
 \osc(w_\varepsilon;J)\geq c_\varepsilon |J|^\varepsilon
\end{equation}
for every nondegenerate interval \(J\subset[0,1]\).
The function is not H\"older of any exponent greater than \(\varepsilon\)
on any nondegenerate interval.
\end{lemma}
\begin{proof}
Choose an integer \(B\geq4\) so large that
\begin{equation}\label{eq:Bchoice}
 \frac{2\pi}{B^{1-\varepsilon}-1}
       +\frac{2}{B^\varepsilon-1}\leq1.
\end{equation}
This is possible because both \(\varepsilon\) and \(1-\varepsilon\) are positive.
Define
\begin{equation}\label{eq:Weierstrass}
 w_\varepsilon(x)=\sum_{j=0}^{\infty}B^{-\varepsilon j}\cos(2\pi B^jx).
\end{equation}
The absolute values are bounded by a summable geometric series, so the series
converges uniformly and defines a continuous function.

Let \(h=|x-y|\in(0,1]\), and choose \(m\geq0\) with
\(B^{-(m+1)}<h\leq B^{-m}\). For the terms \(j\leq m\), the Lipschitz bound
for cosine gives
\[
\begin{split}
 \sum_{j=0}^{m}B^{-\varepsilon j}
   |\cos(2\pi B^jx)-\cos(2\pi B^jy)|
 &\leq2\pi h\sum_{j=0}^{m}B^{(1-\varepsilon)j}\\
 &\leq C h B^{(1-\varepsilon)m}\leq C h^\varepsilon,
\end{split}
\]
since \(B^m\leq h^{-1}\). For the remaining terms,
\[
 2\sum_{j=m+1}^{\infty}B^{-\varepsilon j}
 =\frac{2B^{-\varepsilon(m+1)}}{1-B^{-\varepsilon}}
 \leq C h^\varepsilon.
\]
This proves \(w_\varepsilon\in C^\varepsilon\).

To obtain a lower bound, it suffices to consider a closed interval
\(J=[a,b]\); continuity makes the oscillation on an interval equal to that
on its closure. Write \(r=b-a>0\), and choose the smallest \(n\geq1\) with
\(2B^{-n}\leq r\). Then
\(B^{-n}>r/(2B)\). The interval contains a full grid interval
\([kB^{-n},(k+1)B^{-n}]\): take \(k=\lceil aB^n\rceil\), so its right endpoint
is at most \(a+2B^{-n}\leq b\).
At the left endpoint \(x=kB^{-n}\) and midpoint
\(y=(k+1/2)B^{-n}\), the \(n\)-th term in \eqref{eq:Weierstrass} differs by
\(2B^{-\varepsilon n}\). The absolute contribution of the coarser terms is
at most
\[
 2\pi B^{-n}\sum_{j=0}^{n-1}B^{(1-\varepsilon)j}
 \leq\frac{2\pi}{B^{1-\varepsilon}-1}B^{-\varepsilon n},
\]
and that of the finer terms is at most
\[
 2\sum_{j=n+1}^{\infty}B^{-\varepsilon j}
 =\frac{2}{B^\varepsilon-1}B^{-\varepsilon n}.
\]
By \eqref{eq:Bchoice}, subtracting these possible errors leaves
\[
 |w_\varepsilon(x)-w_\varepsilon(y)|
 \geq B^{-\varepsilon n}>(r/(2B))^\varepsilon.
\]
Thus \(c_\varepsilon=(2B)^{-\varepsilon}\) is valid.
If \(w_\varepsilon\) had a H\"older upper bound of exponent \(\beta>\varepsilon\)
on a nondegenerate interval, then every sufficiently small subinterval of
length \(r\) there would satisfy
\(c_\varepsilon r^\varepsilon\leq C r^\beta\).
Dividing by \(r^\varepsilon\) and letting \(r\downarrow0\) is a contradiction.
\end{proof}

\begin{proposition}[Power decay for genuinely rough overlapping systems]
\label{prop:example}
For every \(0<\varepsilon<1\), there is a two-map overlapping
\(C^{1+\varepsilon}\) IFS with attractor \([0,1]\), not a \(C^2\) IFS,
satisfying \GNI.
Every invariant symbolic H\"older Gibbs measure for this IFS has a
pushforward with polynomial Fourier decay.
\end{proposition}
\begin{proof}
Let \(w=w_\varepsilon\) be furnished by Lemma~\ref{lem:Weierstrass}, and put
\(s=2/3\). Since \(w\) is bounded and nonconstant, \(\|w\|_\infty>0\).
Choose, for example,
\[
 \gamma=\frac{\log(3/2)}{4\|w\|_\infty}>0,\qquad
 Z=\int_0^1e^{\gamma w(y)}\,dy>0,
\]
and define
\[
 f_1(x)=\frac{s}{Z}\int_0^xe^{\gamma w(y)}\,dy,
 \qquad f_2(x)=sx+1-s.
\]
By the fundamental theorem of calculus,
\(f_1'(x)=(s/Z)e^{\gamma w(x)}\), and \(f_2'(x)=s\).
The bounds
\(e^{\gamma\min w}\leq Z\leq e^{\gamma\max w}\) give
\[
 s e^{-\gamma\osc(w;I)}\leq f_1'(x)
       \leq s e^{\gamma\osc(w;I)}.
\]
Our choice satisfies \(\gamma\osc(w;I)\leq\tfrac12\log(1/s)\).
Thus both derivatives lie between \(s^{3/2}>0\) and \(\sqrt s<1\).
Also
\[
 |e^{\gamma w(x)}-e^{\gamma w(y)}|
 \leq\gamma e^{\gamma\|w\|_\infty}|w(x)-w(y)|,
\]
so \(f_1'\) is \(\varepsilon\)-H\"older. These calculations verify all the
standing contraction and regularity hypotheses.

The endpoints are \(f_1(0)=0\), \(f_1(1)=s\), \(f_2(0)=1-s\), and \(f_2(1)=1\).
Both maps are increasing, so their image intervals are exactly
\([0,s]\) and \([1-s,1]\). They overlap and their union is \([0,1]\).
Thus \([0,1]\) is the compact fixed set of the contracting set map and is the
attractor \(K\).
If \(f_1'\) were H\"older of exponent \(\beta>\varepsilon\) on an interval,
its positive lower bound and the Lipschitz logarithm would imply the same
regularity for
\(w=(\log f_1'-\log(s/Z))/\gamma\), contrary to Lemma~\ref{lem:Weierstrass}.
In particular \(f_1\) is not \(C^2\), because a \(C^2\) map has a Lipschitz first
derivative on each compact subinterval.

For each \(N\geq1\), choose \(a_N=2^{N-1}1\) and \(b_N=2^N\).
The outer maps in \(a_N\) are affine of derivative \(s\), so
\[
 f_{a_N}'=s^{N-1}f_1',\qquad f_{b_N}'=s^N,
 \qquad
 \tau_{a_N,b_N}(x)=\gamma w(x)-\log Z.
\]
For every word \(v\), the image \(f_v(K)=f_v(I)\) is an interval, and
\[
 |f_v(I)|=\int_0^1|f_v'(x)|\,dx\geq L^{-1}R(v).
\]
Applying the lower oscillation bound on that interval gives
\[
\begin{split}
 \osc(\tau_{a_N,b_N};f_v(K))
 &=\gamma\osc(w;f_v(I))\\
 &\geq\gamma c_\varepsilon|f_v(I)|^\varepsilon
 \geq\gamma c_\varepsilon L^{-\varepsilon}R(v)^\varepsilon.
\end{split}
\]
This verifies \GNI\ with the empty word \(p\), all lengths \(\mathcal N=\N\),
and \(\delta=\gamma c_\varepsilon L^{-\varepsilon}>0\).
Corollary~\ref{cor:finishgeo} gives \AP, and Theorem~\ref{thm:geometric} gives
polynomial Fourier decay for every stated Gibbs pushforward.
\end{proof}

\begin{remark}[The endpoint and singular measures]
For exponent one, use \(w(x)=x\) in the same construction; the resulting
maps are smooth and satisfy \GNI\ with \(\varepsilon=1\).
For \(0<\varepsilon<1\), Proposition~\ref{prop:example} gives the genuinely
rough case, without borrowing smooth UNI.

The conclusion is not confined to absolutely continuous measures. For the IFS
just constructed, fix Bernoulli weights \(p,1-p\) with
\[
 h(p)=-p\log p-(1-p)\log(1-p)<D=-\log r_+,
\]
which is possible since \(h(p)\to0\) as \(p\to1\).
For each \(a>0\), the law of large numbers gives a full symbolic measure set
on which \(\nu(C_{\omega|n})\geq e^{-n(h(p)+a)}\) for all sufficiently large \(n\).
Define the compact sets
\[
 E_{m,a}=\{\omega:\nu(C_{\omega|n})\geq e^{-n(h(p)+a)}
                         \text{ for every }n\geq m\}.
\]
Their union over \(m\) has measure one. At each depth \(n\geq m\), at most
\(e^{n(h(p)+a)}\) words satisfy that probability lower bound, since their
probabilities sum to at most one. The corresponding image intervals cover
\(\pi(E_{m,a})\), and have diameters at most \(e^{-Dn}\).
For any \(s>(h(p)+a)/D\), the sum of the \(s\)-th powers of these covering
diameters is at most
\[
 e^{n(h(p)+a)}e^{-Dns}\longrightarrow0.
\]
Thus \(\dim_H\pi(E_{m,a})\leq(h(p)+a)/D\), and the same holds for their countable
union. Take \(a_j\downarrow0\), and intersect the corresponding Borel full
pushforward-measure sets. The intersection has Hausdorff dimension at most
\(h(p)/D<1\), hence has Lebesgue measure zero. The pushforward is therefore
singular. These Bernoulli measures are included among the invariant H\"older
Gibbs measures covered by the polynomial theorem.
\end{remark}

\begin{remark}[Why oscillation rather than a lower bound for every pair?]
When $0<\varepsilon<1$ no continuous real function $F$ on a
nontrivial interval can satisfy $|F(x)-F(y)|\ge c|x-y|^\varepsilon$
for every pair, with $c>0$. It would be injective and thus monotone.
Partitioning the interval into $m$ equal pieces would force its total
variation to grow at least as $m^{1-\varepsilon}$. This observation
distinguishes our rough example from such a pointwise lower bound.
It does not establish failure of a distributional four-point condition.
\end{remark}

\section{Why neither (GNI) nor (AW) is necessary}\label{sec:necessity}

Even within the aperiodic class, a Gibbs projection can have
polynomial Fourier decay while both tests fail.

\begin{proposition}[An aperiodic affine counterexample to necessity]
\label{prop:notnecessary}
Consider
\[
 f_1(x)=x/2,\qquad
 f_2(x)=x/3+1/2,\qquad
 f_3(x)=x/6+5/6,
\]
with Bernoulli weights \(1/2,1/3,1/6\).
The derivative roof satisfies \AP, and the pushforward is Lebesgue
probability on \([0,1]\), whose Fourier transform is \(O(|\xi|^{-1})\).
Nevertheless \GNI\ fails and even $\mathrm{(AW^+)}$ fails. In particular \AW\ fails for every \(b>0\) and every
allowable Frostman exponent \(d\leq1\).
\end{proposition}
\begin{proof}\leavevmode
\paragraph{The pushforward is Lebesgue measure.}
The image intervals are
\([0,1/2]\), \([1/2,5/6]\), and \([5/6,1]\).
For every bounded Borel \(F\), change variables on each branch to obtain
\[
 \sum_{i=1}^{3}r_i\int_0^1F(f_i(x))\,dx
 =\sum_{i=1}^{3}\int_{f_i([0,1])}F(y)\,dy
 =\int_0^1F(y)\,dy,
 \qquad (r_1,r_2,r_3)=(1/2,1/3,1/6).
\]
Endpoint intersections have Lebesgue measure zero. Thus Lebesgue probability
is stationary for these maps and weights. The stationary measure is unique:
the map \(\rho\mapsto\sum_i r_i(f_i)_*\rho\) contracts the Wasserstein distance
of order one by at most \(\max_i r_i=1/2\), as follows by pushing any coupling
forward branchwise and summing. Hence it is the Bernoulli pushforward in the
statement. Direct integration gives
\[
 \widehat\mu(\xi)=\int_0^1e^{2\pi i\xi x}\,dx
 =\frac{e^{2\pi i\xi}-1}{2\pi i\xi}\quad(\xi\ne0),
\]
whose modulus is at most \(1/(\pi|\xi|)\).

\paragraph{Checking aperiodicity and failure of geometric non-integrability.}
The roof takes the values \(\log2,\log3,\log6\). At a constant sequence,
a hypothetical obstruction \eqref{eq:AP} forces
\(e^{it\log2}=e^{it\log3}=e^{it\log6}=\lambda\).
Dividing the third equality by the first and by the second yields
\(t\log3\in2\pi\Z\) and \(t\log2\in2\pi\Z\).
For \(t\ne0\), this implies that \(\log2/\log3\) is rational.
Writing that ratio as \(p/q\) with positive integers gives \(2^q=3^p\),
contradicting unique factorization. Thus \AP\ holds.
On the other hand, every branch derivative and every finite-composition
derivative is constant. Therefore every \(\tau_{a,b}\) is constant and \GNI\ fails.

\paragraph{Failure of the averaged window condition.}
Here the normalized potential is \(\varphi(i\omega)=\log r_i\), and
\[
 Q_t1=q(t)1,\qquad
 q(t)=\tfrac12e^{it\log2}+\tfrac13e^{it\log3}+\tfrac16e^{it\log6}.
\]
Inductively \(Q_t^n1=q(t)^n1\), and therefore
\(\mathcal A_n(T)=\int_{-T}^{T}|q(t)|^n\,dt\).
Let \(P_n(x)\) denote the probabilities of the distinct values of a sum of
\(n\) independent roof values. These values are determined by the counts of
the three symbols, so there are at most \((n+1)^2\) of them, and
\(q(t)^n=\sum_xP_n(x)e^{itx}\).

For \(z\ne0\), integration by parts or direct integration of the cosine gives
\[
\begin{split}
 \int_{-T}^{T}\left(1-\frac{|t|}{T}\right)e^{itz}\,dt
 &=2\int_0^T(1-t/T)\cos(tz)\,dt\\
 &=\frac{2(1-\cos(Tz))}{Tz^2}
 =T\left(\frac{\sin(Tz/2)}{Tz/2}\right)^2.
\end{split}
\]
At \(z=0\), the integral equals \(T\), the limiting value of this formula.
The transform is real and nonnegative for every \(z\).
Since \(|q(t)|\leq1\), we have \(|q(t)|^n\geq|q(t)|^{2n}\). Expand the square
of the finite sum and use this nonnegative transform:
\[
\begin{split}
 \mathcal A_n(T)
 &\geq\int_{-T}^{T}(1-|t|/T)|q(t)|^{2n}\,dt\\
 &=\sum_{x,y}P_n(x)P_n(y)
       T\left(\frac{\sin(T(x-y)/2)}{T(x-y)/2}\right)^2\\
 &\geq T\sum_xP_n(x)^2\geq\frac{T}{(n+1)^2}.
\end{split}
\]
The final inequality follows from
\(1=(\sum_xP_n(x))^2\leq\#\supp(P_n)\sum_xP_n(x)^2\).
The trivial upper bound is \(\mathcal A_n(T)\leq2T\).
At \(T=e^{bn}\), taking logarithms and dividing by \(n\) gives
\[
 b-\frac{2\log(n+1)}n
 \leq\frac1n\log\mathcal A_n(e^{bn})
 \leq b+\frac{\log2}{n},
\]
so the limit is \(b\). This contradicts any putative bound in \AW\ with
\(\kappa<bd\leq b\), proving its failure.
\end{proof}

\begin{corollary}[A finite-range obstruction]\label{a:finite}
If $\psi$ takes at most $k$ values, then for every normalized Gibbs
weight, every future $x$ and every $T>0$,
\[
 \int_{-T}^T |Q_t^n\one(x)|\,dt\ge T(n+1)^{-(k-1)} .
\]
Thus every affine system fails the enlarged exponential test.
\end{corollary}
\begin{proof}
At fixed $x$ collect the probabilities of the $n$-step histories by
their sums of roof values. The first $k-1$ multiplicities determine
the last, so there are at most $(n+1)^{k-1}$ sums. The same triangular
kernel calculation as above, now applied before integration over $x$,
gives the result. In an affine system the roof depends only on the
first symbol.
\end{proof}
This observation is about the actual roof, not all roofs cohomologous
to a finite-range one: a change by a coboundary can change the test
on the constant input.

The logical conclusions are therefore
\[
 \GNI
 \ \Longrightarrow\ \text{proved uniform high-frequency estimates}
 \ \Longrightarrow\ \AW
 \ \Longrightarrow\ \text{polynomial Fourier decay},
\]
with no separate aperiodicity assumption needed for any of these implications.
Neither \GNI\ nor \AW\ is necessary for the final conclusion.
The restriction \(\kappa<bd\) comes from the Fourier energy estimate
in Section~\ref{sec:fourierproof}. By exploiting the sparsity of large
Fourier coefficients, Section~\ref{wide:sec} requires only \(\kappa<b\).

The tiling example pinpoints the lost information. The absolute value
in $\mathcal A_n$ is taken before returning to the spatial variable.
It cannot use the translations that tile the interval. In particular,
the exact collision criterion of Proposition~\ref{wide:pairs} characterizes
a method of proving decay, not decay itself.

\end{document}